\documentclass[11pt,a4paper,reqno,oneside]{amsart}
\usepackage{yunfan}

\newcommand{\M}{\overline{\mathcal M}}
\newcommand{\one}{\mathbf 1}
\newcommand{\eps}{\epsilon}
\DeclareMathOperator{\HH}{HH}
\newcommand{\Cl}{\mathsf{CL}}
\DeclareMathOperator{\wt}{wt}
\newcommand{\HC}{\mathrm{HC}}
\newcommand{\HP}{\mathrm{HP}}
\newcommand{\Gauss}{\mathcal I}
\newcommand{\G}{\mathcal G}
\newcommand{\T}{\mathcal T}

\usetikzlibrary{arrows.meta,calc}
\definecolor{deep}{HTML}{000000}
\definecolor{accent}{HTML}{0000FF}
\tikzset{
  curve/.style={draw=deep,line width=.8pt},
  arrow/.style={curve,-{Stealth[length=2mm]}},
  dotv/.style={circle,inner sep=0pt,minimum size=5.2pt,fill=deep},
  genus/.style={circle,draw=deep,fill=deep!5,inner sep=1.6pt,
                minimum size=16pt,font=\small},
  tag/.style={text=accent,font=\small,inner sep=2pt,fill=white}}

\title[Categorical enumerative invariants and semisimple CohFTs]
  {Categorical enumerative invariants and\\
   semisimple cohomological field theories}
\author{Yunfan He}
\address[Yunfan He]{Beijing International Center for Mathematical Research, Peking University, Beijing, China}
\email{he\_yunfan@pku.edu.cn}
\author{Zhuoke Yang}
\address[Zhuoke Yang]{Beijing Institute of Mathematical Sciences and Applications, Beijing, China}
\email{yangzhuoke@bimsa.cn}
\hypersetup{
  pdftitle={Categorical enumerative invariants and semisimple cohomological field theories},
  pdfauthor={Yunfan He and Zhuoke Yang}
}

\begin{document}
\begin{abstract}
We realize the descendant integrals of every semisimple cohomological
field theory over \(\CC\) with a flat unit as categorical enumerative
invariants for all stable \((g,n)\) with \(n\ge1\). Our construction
starts from a product of Clifford algebras. A change of splitting of
the noncommutative Hodge filtration implements the \(R\)-matrix action
in Givental--Teleman reconstruction. Using the divisor equation of Shen
and Tu, we show that varying the higher multiplications produces the
translation required to preserve the flat unit.
\end{abstract}

\maketitle
\tableofcontents

\section{Introduction}\label{sec:intro}

Following Costello \cite{Costello_07}, C\u{a}ld\u{a}raru and Tu \cite{Caldararu-Tu_24}
defined the categorical enumerative invariants (CEI) \(F^{A,s}_{g,n}\)
of a smooth cyclic \(A_\infty\)-algebra \(A\) with a splitting \(s\)
of its noncommutative Hodge filtration. Tu \cite[Theorem~A]{Tu_21}
proved that the CEI of the ground field coincide with the
Gromov--Witten invariants of a point. For the Clifford algebra
\(\Cl\) on one odd generator, Amorim and Tu
\cite[Example~6.8]{Amorim-Tu_22} obtained the same invariants
using the canonical splitting.

Amorim and Tu \cite[Remark~6.10]{Amorim-Tu_22} further suggested that a
suitable splitting for \(\Cl\) should recover the cohomological
field theory (CohFT) given by the total Chern class of the Hodge
bundle \(\mathbb E\). Its descendants are the linear Hodge integrals
\[
 \int_{\M_{g,n}}\lambda_r\psi_1^{k_1}\cdots\psi_n^{k_n},
 \qquad \lambda_r=c_r(\mathbb E).
\]

More generally, which CohFTs have descendants given by CEI?
C\u{a}ld\u{a}raru and Tu \cite[Proposition~6.13]{Caldararu-Tu_24}
showed that varying \(s\) with \(A\) fixed gives Givental's
\(R\)-matrix action on CEI.
The main difficulty in the semisimple case is to realize the translation
required to preserve the flat unit. We do so by varying the higher
multiplications and obtain the following result.

\begin{theorem}\label{thm:main}
Let \(\Omega\) be a semisimple CohFT on a finite-dimensional complex
vector space \(V\) with metric \(\eta\) and flat unit \(\one\).
There exist a smooth, finite-dimensional, strictly unital cyclic
\(A_\infty\)-algebra \(A\) with an odd pairing, a symplectic splitting \(s\)
of its noncommutative Hodge filtration, and an isometry
\(\iota\colon V\xrightarrow{\sim}\HH_\bullet(A)[1]\) such that
\(s(\iota(\one))=\Xi_A\) and
\begin{equation}\label{eq:main}
 F^{A,s}_{g,n}\bigl(\iota(x_1)z^{k_1},\ldots,\iota(x_n)z^{k_n}\bigr)
 =\int_{\M_{g,n}}\Omega_{g,n}(x_1,\ldots,x_n)
                     \prod_{j=1}^n\psi_j^{k_j}
\end{equation}
for \(n\ge1\), \(2g-2+n>0\), \(x_j\in V\) and \(k_j\ge0\).
As a strictly unital \(A_\infty\)-algebra, \(A\) is isomorphic to
a product of \(\dim V\) copies of the Clifford algebra on one odd
generator.
\end{theorem}

Here \(\Xi_A\) is the strong Calabi--Yau class of the trace
(\cref{def:trace}). Reducing \(s(\iota(\one))=\Xi_A\) modulo \(u\)
gives \(\iota(\one)=\phi_A\), so \(s\) is compatible with the trace.
All pairings are bilinear over \(\CC\), and \(\HH_\bullet(A)[1]\)
carries the Mukai pairing.

In \eqref{eq:main}, \(\psi_j\) is the \(j\)-th cotangent line class on
\(\M_{g,n}\). We normalize the CEI as in \cref{def:cei} and write
\(z=-u\), where \(u\) is the cyclic variable.
We denote the genus parameter of \cite[Definition~2.5]{Limits26}
by \(\kappa\) and set \(\kappa=-\hbar\) in the generating series.\footnote{%
With this convention, our genus-\(g\) correlators differ by a factor
of \((-1)^g\) from the scalar correlators obtained from the graph sum
in \cite[(2.9)]{Limits26}.}

For fixed \(\dim V\), the underlying \(A_\infty\)-algebras in our
construction are all isomorphic and hence Morita equivalent. How then
can they give rise to different CohFTs? The isomorphisms need not be
cyclic. On a fixed product of Clifford algebras, both the Calabi--Yau
class and the splitting can vary.

Let \(\omega\) be the degree-zero part of \(\Omega\). By
Givental--Teleman reconstruction \cite{Givental_01a}, \cite[Theorem~2]{Teleman_12},
\cite[Theorem~7]{Pandharipande_18}, the descendants of \(\Omega\) are given by
\[
 F^\Omega=\G_R\T_{T_R}F^\omega,\qquad T_R(z)=z(\one-R(z)\one).
\]
Here \(\T_{T_R}\) represents the insertion of \(T_R\) at additional
marked points, and \(\G_R\) denotes the action of the
symplectic matrix \(R(z)=I+O(z)\) on the legs and edges of stable graphs.

For each primitive idempotent \(p_i\) of \(V\), we take a copy of
\(\Cl\) with pairing rescaled by a square root of \(\eta(p_i,p_i)\).
By the computation of Amorim and Tu \cite[Theorem~6.6 and Examples~6.8--6.9]{Amorim-Tu_22},
the product with the canonical splitting realizes \(F^\omega\).
Composing this splitting on the right with \(R(-u)\) gives
\(\G_R F^\omega\).

\begin{example}\label[example]{ex:M04}
Let \(V=\CC\), with unit \(1\), \(\eta(1,1)=1\),
and \(R(z)=1-az+O(z^2)\). The flat unit axiom implies that
\(\Omega_{0,4}(1,1,1,1)=1\), whose integral over \(\M_{0,4}\)
vanishes. By the graph formula in \cref{def:action}, the term
\(-az\) in \(R(z)\) contributes \(-a\) at each of the four legs.
The edge factor has constant term \(a\), so each of the three
boundary points of \(\M_{0,4}\) corresponding to the partitions
\(12\mid34\), \(13\mid24\) and \(14\mid23\) contributes \(a\). Thus
\[
 (\G_R F^\omega)_{0,4}(1,1,1,1)=-4a+3a=-a.
\]
The translation in \cref{def:translation} supplies the missing \(a\)
at the fifth marked point, since \(T_R(z)=az^2+O(z^3)\) and
\[
 \int_{\M_{0,5}}\psi_5^2=1.
\]

How can we produce the missing \(a\) on the categorical side?
In the formulation of Amorim and Tu~\cite[Section~1.2]{Amorim-Tu_22}, the
splitting lifts a weak Calabi--Yau class to a strong one. In our
example, we choose the higher multiplications on \(\Cl\) so that
the trace represents this lift. For the odd generator \(\eps\),
the formula in \cref{prop:inverse} gives \(m_2(\eps,\eps)=\tfrac12\,1\)
and \(m_4(\eps^{\otimes4})=-\tfrac a3\,1\).
Applying \cref{prop:single}, which we deduce from the divisor equation
of Shen and Tu, we find that this \(m_4\) gives the insertion \(az^2\)
at the fifth marked point.
Its contribution cancels the \(-a\) from the \(R\)-matrix action.
\end{example}

We can generalize this idea to realize any translation
\(T(z)\in z^2V[[z]]\). On each copy of \(\Cl\) we vary
\(m_4,m_6,\ldots\) while keeping \(m_2\) and the cyclic pairing fixed.
We transport the canonical splitting of \(\Cl\) to each factor via
an \(A_\infty\)-isomorphism and call the direct sum of the resulting
splittings the \emph{reference splitting}. In this splitting, the
Calabi--Yau class of the trace can be any series
\(\Gamma(u)\in V[[u]]\) with \(\Gamma(0)=\one\).

Once the algebra is constructed, we can compose the reference splitting
on the right with any symplectic matrix \(P(u)=I+O(u)\) to obtain a
splitting \(s\). Since we do not yet require \(s\) to be compatible
with the trace, we can choose \(\Gamma\) and \(P\) independently.
By \cref{thm:master}, the corresponding CEI on \(V\) are given by
\[
 F_{\Gamma,P}=\G_{P(-z)}\T_{\,z(\one-\Gamma(-z))}F^\omega .
\]
Comparing the two formulas, we obtain \cref{thm:main} by taking
\begin{equation}\label{eq:choice}
 P(u)=R(-u),\qquad \Gamma(u)=P(u)\one .
\end{equation}
The second equality gives the trace condition \(s(\iota(\one))=\Xi_A\)
in \cref{thm:main}.

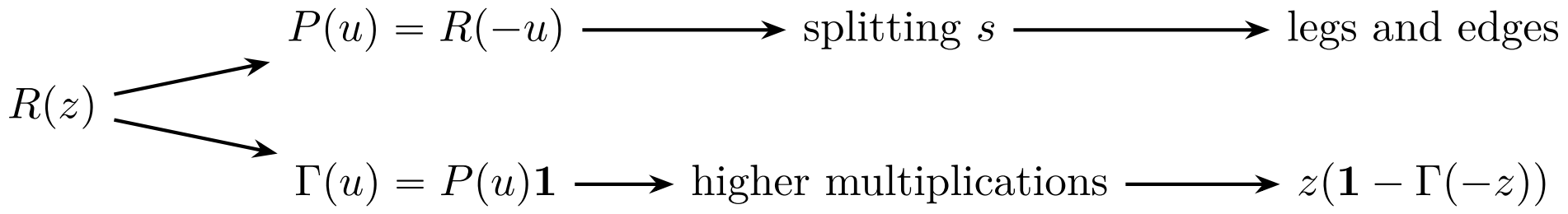
\begin{figure}[htbp]
\centering
\begin{tikzpicture}[font=\small]
 \node (r) at (0,0) {\(R(z)\)};
 \node (p) at (3,.62) {\(P(u)=R(-u)\)};
 \node (g) at (3,-.62) {\(\Gamma(u)=P(u)\one\)};
 \node (s) at (6.8,.62) {splitting \(s\)};
 \node (a) at (6.8,-.62) {higher multiplications};
 \node (l) at (11,.62) {legs and edges};
 \node (t) at (11,-.62) {\(z(\one-\Gamma(-z))\)};
 \draw[arrow] (r)--(p);
 \draw[arrow] (r)--(g);
 \foreach \start/\finish in {p/s,g/a,s/l,a/t}{\draw[arrow](\start)--(\finish);}
\end{tikzpicture}
\caption{The algebra and the splitting associated to \(R(z)\).}
\label{fig:overview}
\end{figure}

At the reference splitting, mixed correlators vanish. It therefore
suffices to consider a single factor of weight \(\lambda\), where
\(\lambda^2=\eta(p_i,p_i)\). To apply the divisor equation of
Shen and Tu \cite[Theorem~6.5]{Shen-Tu_26} along a family
\(\gamma_t(u)\), we seek a fixed \(P(u)\) satisfying
\(P(u)\gamma_t(0)=\gamma_t(u)\). For \(\gamma_t(u)=\lambda+th(u)\)
with \(h(0)=0\), this would require \(P(u)\lambda=\lambda+th(u)\)
for all \(t\), which is impossible unless \(h=0\).

The idea is to keep \(\lambda\) fixed and let the constant terms of
two auxiliary factors vary with \(t\). In the proof of \cref{prop:single}
we find a single symplectic matrix \(P_*(u)\) such that for all \(t\),
\[
 P_*(u)\begin{pmatrix}\lambda\\1+t/2\\\ii(1-t/2)\end{pmatrix}
 =\begin{pmatrix}\lambda+th(u)\\ \ast\\ \ast\end{pmatrix}.
\]
We can now apply the divisor equation to this larger family.
When we return to the reference splitting and take all \(n\ge1\)
insertions in the first factor, the two auxiliary factors no longer
contribute. Thus each time we differentiate with respect to \(t\),
we insert \(-zh(-z)\) at one more marked point. Taylor's formula
then gives the translation.

\medskip
\noindent\textbf{Organization of the paper.}
In \cref{sec:cei} we recall the definition of CEI and the
change-of-splitting formula. In \cref{sec:cohft} we compare
this formula with Givental--Teleman reconstruction. We construct
the cyclic models in \cref{sec:models} and prove the translation
formula and \cref{thm:main} in \cref{sec:proof}. In
\cref{sec:hodge} we compute the potential of the cyclic algebra
realizing the linear Hodge integrals.

\medskip
\noindent\textbf{Acknowledgments.}
After sending a preliminary version of this paper to Junwu Tu,
we learned from him that he had previously obtained a related
translation formula for categorical enumerative invariants and
communicated it to Andrei C\u{a}ld\u{a}raru in 2025. We thank him
for bringing his earlier work to our attention and for his
encouragement.

\medskip
\noindent\textbf{AI disclosure.}
This work involved multi-round interaction with AI (GPT-6.3 Astra).
Codex assisted with the writing. The authors verified the mathematical
arguments and the final text.

\section{Categorical enumerative invariants}\label{sec:cei}

\subsection{Cyclic \texorpdfstring{\(A_\infty\)}{A∞}-algebras and splittings}

We begin by recalling the notions of a cyclic \(A_\infty\)-algebra
and a splitting of its noncommutative Hodge filtration.

Our algebras and Hochschild chains are \(\mathbb Z/2\)-graded.
For a homogeneous element \(a\in A\), let \(|a|\) and \(p_a=|a|+1\)
denote its degrees in \(A\) and \(A[1]\), respectively.
The Koszul sign rule applies to both elements and maps.
We follow C\u{a}ld\u{a}raru and Tu~\cite[Section~3.1]{Caldararu-Tu_24} for the
\(A_\infty\) operations and Amorim and Tu~\cite[(12)]{Amorim-Tu_22} for the
cyclic pairing.

\begin{definition}\label[definition]{def:alg}
Let \(A\) be a finite-dimensional \(A_\infty\)-algebra. Its
structure maps \(m_r\colon A[1]^{\otimes r}\to A[1]\), \(r\ge1\),
are odd, and the coderivation they induce on the reduced tensor
coalgebra of \(A[1]\) squares to zero.
We say that \(A\) is \emph{strictly unital} if there exists an even
element \(1_A\in A\) such that
\begin{equation}\label{eq:unit}
 m_2(1_A,a)=a,\qquad m_2(a,1_A)=(-1)^{|a|}a,
 \qquad m_r(\ldots,1_A,\ldots)=0\quad(r\ne2).
\end{equation}
An odd nondegenerate pairing \(c\colon A\otimes A\to\CC\) is
\emph{cyclic} if
\[
 \begin{aligned}
 c(a,b)&=-(-1)^{p_ap_b}c(b,a),\\
 c(m_r(a_0,\ldots,a_{r-1}),a_r)
   &=(-1)^{p_{a_0}\sum_{i=1}^r p_{a_i}}
      c(m_r(a_1,\ldots,a_r),a_0).
 \end{aligned}
\]
\end{definition}

Throughout, we assume
that \(A\) is strictly unital, cyclic, and smooth. Smoothness means
that the diagonal bimodule of \(A\) is perfect. Strict unitality and cyclicity imply \(c(1_A,m_2(a,b))=c(a,b)\).

Let \(L=C_\bullet^{\rm red}(A)[1]\) be the shifted reduced
Hochschild chain complex of \(A\). For \(a_0,\ldots,a_r\in A\),
we write \(a_0|a_1|\cdots|a_r\) for the tensor
\(a_0\otimes\bar a_1\otimes\cdots\otimes\bar a_r\), where
\(\bar a_i\) is the image of \(a_i\) in \(A/(\CC\cdot 1_A)\).
If the \(a_i\) are homogeneous, this chain has degree
\(\sum_{i=0}^r p_{a_i}\) in \(L\).
We use the homological shift \(V[r]_j=V_{j-r}\) modulo two.
Let \(\sigma_r\) be the shift map and \(b_0,B_0\) the unshifted
Hochschild differential and Connes operator. On \(L\) we use
\[
 b\sigma_1=-\sigma_1 b_0,\qquad B\sigma_1=-\sigma_1 B_0
\]
as in \cite[Section~2.1]{Limits26}. Both operators are odd and
satisfy \(b^2=B^2=bB+Bb=0\). For an even variable \(u\), put
\begin{equation}\label{eq:modes}
 D=b+uB,\qquad L_+=L[[u]],\qquad
 L_-=L((u))/uL_+\simeq L[u^{-1}].
\end{equation}
Both \(L_+\) and \(L_-\) contain the constant mode.
We denote by \(\pi_-\) and \(\pi_{>0}\) the projections onto the
nonpositive and strictly positive powers of \(u\), respectively.
We also denote by \(D\) the induced differential on \(L_-\), which
is given by \(\pi_-D\) under the above identification. We will use
the notation
\begin{equation}\label{eq:groups}
 \begin{aligned}
 H&=H(L,b)=\HH_\bullet(A)[1], & \HP&=H(L((u)),D),\\
 \HC^-&=H(L_+,D), &\HC&=H(L_-,D).
 \end{aligned}
\end{equation}
Here \(\HC^-\), \(\HC\) and \(\HP\) are the negative cyclic,
cyclic and periodic cyclic homology of \(A\), all shifted by one.

\emph{Throughout this paper we assume that the shifted Hochschild
homology \(H=\HH_\bullet(A)[1]\) is concentrated in even degree.}
For the algebras constructed in \cref{sec:models}, this follows
from the computation after \eqref{eq:words} and \cref{lem:blocks}.

Since \(u\) is even, each column \(u^pH\) on the first page of the
noncommutative Hodge-to-de Rham spectral sequence is purely even.
Each \(d_r\) for \(r\ge1\) has odd degree and hence vanishes.
Thus the spectral sequence degenerates at \(E_1\). In particular,
\(\HC^-\) is a free \(\CC[[u]]\)-module and \(\HC^-/u\HC^-=H\),
see~\cite[Section~3.4]{Caldararu-Tu_24},~\cite[Remark~1.5 and Section~2.4]{Shen-Tu_26}.

Following Shen and Tu~\cite[(2.18)]{Shen-Tu_26}, we denote by \(\eta_L\)
the \emph{Mukai pairing} on the shifted Hochschild chains \(L\).
The algebra \(A\) is smooth by assumption and proper since it is
finite-dimensional. By Sheridan~\cite[Proposition~5.24]{Sheridan_19}, the
induced pairing \(\eta\) on \(H\) is therefore nondegenerate.

We extend \(\eta_L\) to the \emph{higher residue pairing} \(K\) on
\(L((u))\) by applying the involution \(u\mapsto -u\) in the first
argument. Thus for \(x,y\in L\) and \(i,j\in\mathbb Z\),
\begin{equation}\label{eq:K}
 K(xu^i,yu^j)=(-1)^i u^{i+j}\eta_L(x,y).
\end{equation}
The pairing \(K\) descends to \(H((u))\) and \(\HP\) upon taking
homology with respect to \(b\) and \(D=b+uB\), respectively.
We use the same notation for the induced pairings.

For \(p\in L_+\) and \(q\in L((u))\), the constant term
\(E(p,q)=[u^0]K(p,q)\) depends only on the class of \(q\) modulo
\(uL_+\). Thus we obtain pairings on chains and on homology,
respectively,
\[
 E\colon L_+\otimes L_-\longrightarrow\CC,\qquad
 E\colon \HC^-\otimes\HC\longrightarrow\CC.
\]
The coefficient \(\omega_{\rm res}=[u^1]K\) is the symplectic form
used in \cref{sec:split}.

On \(H((u))\) the formula for \(K\) uses \(\eta\) in place of \(\eta_L\).
For \(p\in H[[u]]\) and \(q\in H[u^{-1}]\), our first-slot
involution gives
\[
 E(p,q)=\omega_{\rm res}(q,up)=-\omega_{\rm res}(up,q).
\]
Since the involution sends \(z^k=(-u)^k\) to \(u^k\), the descendant
insertion \(xz^k\) picks out the coefficient \(q_k\) of \(u^{-k}\) in
\(q\in H[u^{-1}]\) and pairs it with \(x\). Thus
\begin{equation}\label{eq:labels}
 E(xz^k,q)=\eta(x,q_k),\qquad
 E(xz^k,yu^{-i})=\delta_{ik}\eta(x,y).
\end{equation}

We use the term splitting in the sense of
\cite[Definition~2.4]{Limits26}.

\begin{definition}\label[definition]{def:splitting}
A \emph{symplectic splitting} of the noncommutative Hodge
filtration is a parity-preserving linear section
\(s\colon H\to\HC^-\) of reduction modulo \(u\) such that
\[
 K(s(x),s(y))=\eta(x,y)\quad\text{in }\CC[[u]]
 \qquad(x,y\in H).
\]
\end{definition}

Extending \(s\) by \(\CC[[u]]\)-linearity gives an isometry
\(H[[u]]\simeq\HC^-\). Inverting \(u\) then yields the isometry
\(H((u))\simeq\HP\). We denote both maps by \(s\). Since \(\HC^-\)
has no \(u\)-torsion, the exact sequence of complexes
\(0\to uL_+\to L((u))\to L_-\to0\) gives
\(\HC=\HP/u\HC^-\). Thus \(s\) also identifies \(H[u^{-1}]\)
with \(\HC\).

Amorim and Tu \cite[Example~2.27]{Amorim-Tu_22} associate a trace to the
cyclic pairing on \(A\). Following Shen and Tu
\cite[(3.6), (3.13)]{Shen-Tu_26}, we use \(E\) to identify this trace
with a class in \(\HC^-\).

\begin{definition}\label[definition]{def:trace}
The \emph{trace} \(\tau_A\colon\HC\to\CC\) is induced by the
functional on \(L_-\) given by
\[
 \tau_A\bigl((a_0|\cdots|a_r)u^{-j}\bigr)
 =\delta_{j0}\delta_{r0}\,c(1_A,a_0)\qquad(j\ge0).
\]
The corresponding \emph{strong Calabi--Yau class}
\(\Xi_A\in\HC^-\), also called the \emph{class of the trace}, is determined by
\begin{equation}\label{eq:duality}
 E(\Xi_A,q)=\tau_A(q)\qquad(q\in\HC).
\end{equation}
We denote by \(\phi_A\in H\) the reduction of \(\Xi_A\) modulo \(u\).
We say that \(s\) is \emph{compatible with the trace} if
\(s(\phi_A)=\Xi_A\).
\end{definition}

Thus \(s\) is compatible with the trace precisely when the series
\(s^{-1}\Xi_A\in H[[u]]\) is constant. We will need this condition
in \cref{sec:proof} to apply the divisor equation.

\subsection{Partially directed graphs}

We recall the notion of a partially directed graph introduced by
C\u{a}ld\u{a}raru and Tu \cite[Definition~8.2]{Caldararu-Tu_24}.
We consider only stable graphs.

\begin{definition}\label[definition]{def:pdg}
A \emph{partially directed graph} of type \((g,k,l)\) is a connected
graph \(G\) of genus \(g\) with \(k\) incoming legs and \(l\) outgoing
legs, equipped with a spanning tree \(T\) and an orientation on a
subset of its internal edges.

Each vertex \(v\) carries a genus \(g_v\ge0\). Write \(n_v\) for its
valence, counting each leg once and each loop twice. The genus and
stability conditions are
\begin{equation}\label{eq:genus}
 \sum_v g_v+b_1(G)=g,\qquad 2g_v-2+n_v>0\quad\text{for every }v.
\end{equation}
Here \(b_1(G)=|E(G)|-|V(G)|+1\) is the first Betti number of \(G\),
where \(E(G)\) and \(V(G)\) are the sets of internal edges and
vertices, respectively.

Incoming legs are inputs and outgoing legs are outputs.
Each directed edge runs from an output at its source to an input
at its target, while an undirected edge joins two outputs.
Every vertex must have at least one input, and \(G\) must have no
directed cycles.
\end{definition}

We mainly consider partially directed graphs of type \((g,1,n-1)\) with \(g\ge0\),
\(n\ge1\) and \(2g-2+n>0\). Automorphisms may permute the unlabeled
outgoing legs but must preserve the incoming leg, the vertex genera,
the edge directions, and \(T\).

We recall the definition of the weight \(\wt(G)\) from
\cite[Definition~2.6 and (2.34)]{Shen-Tu_26}. For \(e\in T\), contract
\(e\) together with all directed edges joining its endpoints. If \(r\) edges
are contracted, the genus of the new vertex is the sum of the two
genera plus \(r-1\). We call \(e\) \emph{contractible} if the
resulting graph \(G/e\) is again a partially directed graph.
Denote by \(T_{\rm c}\) the set of contractible edges of \(T\)
and by \(m(G)\) the number of internal edges which are not loops.
Then
\begin{equation}\label{eq:weight}
 \wt(G)=
 \begin{cases}
 1,& T=\varnothing,\\[2pt]
 \displaystyle\frac{1}{m(G)}\sum_{e\in T_{\rm c}}\wt(G/e),
      & T\ne\varnothing .
 \end{cases}
\end{equation}

\begin{figure}[htbp]
\centering
\begin{tikzpicture}[x=1cm,y=1cm,baseline=(current bounding box.center)]
 \node[dotv] (v) at (0,0) {};
 \draw[arrow] (-1.45,0)--(v);
 \draw[curve] (v)--(1.1,.65) (v)--(1.25,0) (v)--(1.1,-.65);
 \node[tag] at (0,-1.04) {one vertex};
 \node[dotv] (w) at (4.0,0) {};
 \node[dotv] (x) at (5.5,0) {};
 \draw[arrow] (2.85,0)--(w);
 \draw[arrow,line width=1.5pt,draw=accent] (w)--(x);
 \draw[curve] (w)--(4.42,.8) (x)--(6.45,.55) (x)--(6.45,-.55);
 \node[tag] at (4.65,-1.04) {a directed tree edge};
 \node[dotv] (y) at (9.45,-.25) {};
 \draw[arrow] (8.05,-.25)--(y);
 \draw[curve] (y) .. controls +(1.55,1.35) and +(-1.55,1.35) .. (y);
 \node[tag] at (9.45,-1.04) {a loop};
\end{tikzpicture}
\caption{The two graphs for \((g,n)=(0,4)\) and the graph with
a loop for \((g,n)=(1,1)\). All vertices have genus zero. The
incoming leg is on the left and the thick edge belongs to \(T\).}
\label{fig:pdg}
\end{figure}
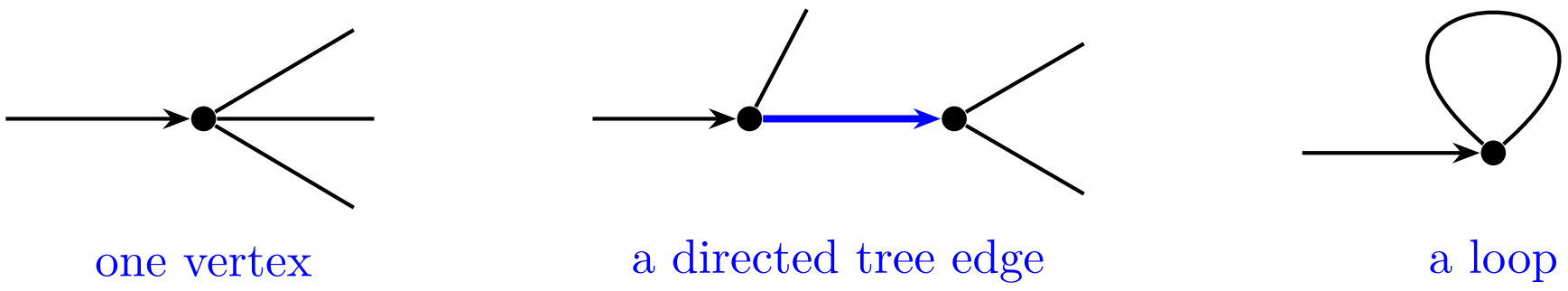

All three graphs in \cref{fig:pdg} have weight one.
The first two have \(3!\) and \(2!\) automorphisms, respectively,
arising from permutations of the outgoing legs. The unique
nontrivial automorphism of the third graph interchanges the two
ends of the loop \cite[Example~2.7]{Shen-Tu_26}.

\subsection{The graph formula for CEI}

We now describe the graph formula based on
\cite[Theorem~9.1]{Caldararu-Tu_24} and
\cite[Theorem~2.5, (2.32)--(2.33)]{Shen-Tu_26}. Recall that in our
convention the involution \(u\mapsto -u\) acts on the first argument of \(K\).

To each partially directed graph \(G\) of type \((g,1,n-1)\) we associate a map
\[
 \rho_G\colon L_+[1]\longrightarrow\Sym^{n-1}L_-.
\]
For the vertices we use the combinatorial model of C\u{a}ld\u{a}raru, Costello and
Tu \cite{Caldararu-Costello-Tu_20} and normalize the string vertices as in
\cite[Theorem~5.9 and Definition~5.10]{Caldararu-Tu_24}.

\begin{definition}\label[definition]{def:vertex}
Let \(v\) be a vertex of genus \(h\) with \(k\ge1\) inputs and \(l\)
outputs, where \(2h-2+k+l>0\). Consider smooth curves of genus \(h\)
with \(k+l\) marked points and parametrized coordinate disks
whose closures are pairwise disjoint. We take the homotopy quotient
by rotations of the disks and by \(S_k\times S_l\), using
\(\mathrm{sgn}_k[-k]\) on the inputs and the trivial representation
on the outputs.

The \emph{combinatorial string vertex} \(\widehat{\mathcal V}_{h,k,l}\)
is the coefficient of type \((h,k,l)\) in the surface
Maurer--Cartan element.
We normalize \(\widehat{\mathcal V}_{0,1,2}\) to be one half of
the basic pair-of-pants graph \cite[Theorem~2.2]{Limits26}.
\end{definition}

We now explain how to evaluate the string vertices on \(A\).
Let \(\rho^{A,\mathrm{tw}}\) denote the action of black and white
graphs on Hochschild chains \cite[Theorem~2.2 and (2.20)--(2.26)]{Shen-Tu_26}.
Each black vertex contributes a cyclic tensor
\(c(m_r(-,\ldots,-),-)\), each internal edge contributes \(c^{-1}\),
and each white vertex contributes a Hochschild chain at an output.
Evaluating the string vertex \(\widehat{\mathcal V}_{h,k,l}\) gives the operation
\begin{equation}\label{eq:vertex}
 \widehat\beta^A_{h,k,l}
   =\rho^{A,\mathrm{tw}}_{h,k,l}(\widehat{\mathcal V}_{h,k,l})
   \colon \Sym^k(L_+[1])\longrightarrow\Sym^l L_- .
\end{equation}
The shift by one in \eqref{eq:vertex} turns graded antisymmetry in
the inputs into graded symmetry. Let \(\sigma\colon L_+\to L_+[1]\)
denote the degree-shifting map. On \(L_+[1]\) the differential
sends \(\sigma p\) to \(-\sigma Dp\).
For a single input the marking \(u^{-i}\) pairs with
\(\sigma(u^jx)\) with mode factor \((-1)^i\delta_{ij}\)
relative to the twisted action \cite[(2.20)]{Shen-Tu_26}.
For several inputs this action includes the graded tensor and
permutation signs. At fixed \((h,k,l)\) the total input and output
markings are bounded \cite[(2.3)--(2.4)]{Limits26}.

Let us explain the edge operators of Shen and Tu
\cite[(2.37)--(2.44)]{Shen-Tu_26} using \cref{fig:pdg}.
In the middle graph both vertices give \(\widehat\beta^A_{0,1,2}\).
We sew one output of the first vertex to the input of the second,
letting one coordinate disk make a full turn relative to the other.
The Connes operator \(B\) gives this circle action on Hochschild
chains. Writing \(q_0=[u^0]q\), we obtain the \emph{twisted sewing} map
\[
 \Theta\colon L_-\longrightarrow L_+[1],\qquad
 \Theta q=\sigma Bq_0.
\]

The directed edge in the middle graph belongs to the spanning tree.
It carries a homotopy from \(\Theta\) to zero determined by the splitting.
Choose an even lift \(S=I+O(u)\) of \(s\) on chains. Extending
\(S\) by \(u\)-linearity gives an isomorphism of complexes
\[
 S\colon (L[[u]],b)\longrightarrow (L_+,D).
\]
We extend \(S\) and \(S^{-1}\) to Laurent series. Representing
\(q\in L_-\) by a polynomial in \(u^{-1}\), we put
\begin{equation}\label{eq:propagator}
 U_S\colon L_-\longrightarrow L_+,\qquad
 U_Sq=-u^{-1}S\pi_{>0}S^{-1}q.
\end{equation}
For instance, \(U_Sx=(Sx-x)/u\) for \(x\in L\).

In the last graph in \cref{fig:pdg}, we sew together the two
outputs \(q,r\) of \(\widehat\beta^A_{0,1,2}\). We now apply \(B\)
to \(q_0\) and pair the result with \(r_0\) using the Mukai pairing.
To obtain a homotopy for this operation, we pair \(U_Sq\) with \(r\)
and put
\[
 H_S\colon L_-\otimes L_-\longrightarrow\CC,\qquad
 H_S(q,r)=-E(U_Sq,r).
\]
With our conventions, the two identities in
\cite[Lemma~2.8]{Shen-Tu_26} read
\[
 [D,\sigma U_S]=\Theta,\qquad
 [D,H_S](q,r)=\eta_L(Bq_0,r_0),
\]
where \([D,-]\) denotes the differential on the Hom complex.

Since the two ends of an undirected edge can be interchanged,
we need a graded symmetric pairing. The lift \(S\) is only required
to preserve \(K\) on homology, so \(H_S\) need not be graded
symmetric on chains. By \cite[Lemma~7.7]{Caldararu-Tu_24}, the pairing condition
in \cref{def:splitting} allows us to choose an odd graded
skew-symmetric homotopy
\[
 \delta\colon L_-\otimes L_-\longrightarrow\CC,\qquad
 [D,\delta]=H_S-H_S^{\rm sym},
\]
where \(H_S^{\rm sym}\) is the graded symmetrization of \(H_S\).

A vertex of genus \(h\) with \(k\) inputs and \(l\) outputs carries
\(\widehat\beta^A_{h,k,l}\) as defined by \eqref{eq:vertex}.
At the incoming leg we send \(\sigma p\) to \(\sigma Sp\).
At each outgoing leg we apply \(\pi_-S^{-1}\). The operator
assigned to an internal edge \(e\) is given by
\begin{equation}\label{eq:edge-table}
\begin{array}{c|cc}
 & e\in T & e\notin T\\ \hline
 \text{directed} & \sigma U_S & \Theta\\
 \text{undirected} & \delta & H_S^{\rm sym}
\end{array}
\end{equation}
In \cref{fig:pdg} the directed edge carries \(\sigma U_S\)
and the loop carries \(H_S^{\rm sym}\).
All these decorations are independent of the genus parameter.

At each vertex we project the inputs to the graded symmetric power
and sum over all \(l!\) assignments of the outputs to the outgoing
half-edges with their Koszul signs. We project the remaining outputs
to \(\Sym^{n-1}L_-\). Write \(\operatorname{Comp}_G\) for the resulting
composition with the local signs of \cite[Section~8.4]{Caldararu-Tu_24}.
Following \cite[(2.9)]{Limits26}, we set
\[
 \rho_G=(-1)^{|V(G)|-1}\operatorname{Comp}_G .
\]
The shifted bracket contributes one minus sign per tree edge.

It remains to pair the outputs with the insertions. We write
\(\odot\) for the symmetric product. For \(q_i\in L_-\) and even
\(p_i\in L_+\), the pairing induced by \(E\) on the symmetric
powers is given by
\[
 \left\langle
   \bigodot_{i=1}^{\ell}q_i,\bigodot_{i=1}^{\ell}p_i
 \right\rangle_E
 =\sum_{\tau\in S_\ell}\prod_{i=1}^{\ell} E(p_i,q_{\tau(i)}).
\]
Thus we sum over all bijections between the outputs and the
insertions, without dividing by \(\ell!\).

\begin{definition}\label[definition]{def:cei}
For \(x_1,\ldots,x_n\in H\), choose even cycles in \(L\)
representing them and denote these cycles by the same letters.
For \(k_i\ge0\), put \(p_i=x_i(-u)^{k_i}\in L_+\). The
\emph{categorical enumerative invariants} of \((A,s)\) are given by
\begin{equation}\label{eq:cei}
 F^{A,s}_{g,n}(x_1z^{k_1},\ldots,x_nz^{k_n})
 =(-1)^g\sum_{[G]}\frac{\wt(G)}{|\Aut G|}
  \left\langle
   \rho_G(\sigma p_n),\bigodot_{j<n}p_j
  \right\rangle_E.
\end{equation}
The factor \((-1)^g\) comes from the change of variables
\(\kappa=-\hbar\) in the genus expansion.
The sum is over isomorphism classes of partially directed graphs
of type \((g,1,n-1)\). We use \(\sigma p_n\in L_+[1]\) as the input
of \(\rho_G\) and pair the outputs with \(p_1,\ldots,p_{n-1}\).
For \(n=1\), \(\rho_G(\sigma p_1)\) is already a scalar.
\end{definition}

Notice that the splitting \(s\) enters the graph formula only through
the edges and legs.

By \cite[Theorems~8.3 and~9.1]{Caldararu-Tu_24} and \cite[Theorem~2.5]{Shen-Tu_26},
\eqref{eq:cei} gives a symmetric multilinear form on \(H[z]\), independent
of the representatives and the choices of \(S\) and \(\delta\).

\begin{lemma}\label[lemma]{lem:tame}
The forms \(F^{A,s}_{g,n}\) are \emph{tame}, i.e.,
\[
 F^{A,s}_{g,n}(x_1z^{k_1},\ldots,x_nz^{k_n})=0
 \quad\text{if}\quad \sum_{i=1}^n k_i>3g-3+n.
\]
\end{lemma}
\begin{proof}
Let \(G\) be a graph contributing to \eqref{eq:cei}, and let \(a_v\)
be the number of inputs at \(v\). By the proof of
\cite[Theorem~A.1]{Caldararu-Tu_24}, the string vertex at \(v\) has degree
\[
 2(3g_v-3+n_v)+a_v-1.
\]
Since \(S^{\pm1}=I+O(u)\), a decoration \(u^{-j}\) at the \(i\)-th
leg can contribute only if \(j\ge k_i\). Such a decoration has
degree \(2j\ge 2k_i\).

Every input except the incoming leg comes from a directed edge,
so \(\sum_v a_v\le 1+|E(G)|\). Thus by \eqref{eq:genus},
\[
 \begin{aligned}
  2\sum_{i=1}^n k_i
  &\le \sum_v\bigl(2(3g_v-3+n_v)+a_v-1\bigr)\\
  &=2(3g-3+n-|E(G)|)+\sum_v(a_v-1)\\
  &\le 2(3g-3+n)-|E(G)|,
 \end{aligned}
\]
which proves the lemma.
\end{proof}

For fixed \(g\) and \(n\), tameness ensures that only finitely
many terms contribute, so we may allow insertions in \(H[[z]]\).

\subsection{Change of splitting}\label{sec:split}

We now compare the CEI of \(A\) for two splittings \(s\) and \(s'\).
There is a unique \(P(u)\in\End(H)[[u]]\) such that \(P(0)=I\)
and \(s'=sP\). Since both splittings
preserve the higher residue pairing, we have
\(P(-u)^*P(u)=I\), where \(^{*}\) denotes the adjoint with
respect to \(\eta\). By \cref{def:trace}, the splitting
\(sP\) is compatible with the trace if and only if
\[
 P(u)\phi_A=s^{-1}\Xi_A .
\]
To see how \(P\) acts on the CEI, we recall the Fock space
construction of C\u{a}ld\u{a}raru and Tu~\cite[Sections~3.2--3.3]{Caldararu-Tu_24}.

Consider the \emph{Weyl algebra} of \(H((u))\) with central parameter
\(\hbar\). With \(\kappa=-\hbar\), its relations read
\begin{equation}\label{eq:weyl}
 \begin{aligned}
 [p,q]&=-\kappa\,\omega_{\rm res}(p,q)=\hbar\,\omega_{\rm res}(p,q),\\
 [ux,y]&=\kappa\,\eta(x,y)=-\hbar\,\eta(x,y)\quad(x,y\in H).
 \end{aligned}
\end{equation}
Its quotient by the left ideal generated by \(uH[[u]]\) is the
\emph{Fock space}. As a \(\CC[\hbar]\)-module
it is freely generated by the monomials in a basis of \(H[u^{-1}]\).
The class of \(1\) is called the \emph{vacuum}.

Let \(\mathbf t(z)=\sum_{i\ge0}t_i z^i\), where the \(t_i\) are
formal \(H\)-valued variables. We view elements of the Fock space
as polynomials in the \(t_i\) by identifying \(yu^{-i}\) with the
linear function \(\mathbf t\mapsto\eta(t_i,y)\).

\begin{definition}
The \emph{total descendant potential} \(Z^{A,s}\) of \((A,s)\)
is defined by
\begin{equation}\label{eq:Z}
 \log Z^{A,s}(\mathbf t)-\log Z^{A,s}(0)
 =\sum_{\substack{2g-2+n>0\\n\ge1}}
     \frac{\hbar^{g-1}}{n!}\,
     F^{A,s}_{g,n}(\mathbf t,\ldots,\mathbf t).
\end{equation}
Here we invert \(\hbar\) and then complete with respect to the
weight \(2g-2+n\). We consider potentials up to multiplication
by a scalar independent of \(\mathbf t\).
\end{definition}

By \eqref{eq:labels}, contracting with \(x(-u)^k\) amounts to
differentiating with respect to \(t_k\) in the direction \(x\).
Thus \(n\) such derivatives of \(\hbar\log Z^{A,s}\) at
\(\mathbf t=0\) recover the CEI as the coefficients of \(\hbar^g\).

Let \(\mathcal D^{A,s}\) denote the total descendant potential of
\cite[Definition~6.12]{Caldararu-Tu_24}, with the weight variable
\(\lambda\) suppressed. The residue pairing in
\cite[Section~3.2]{Caldararu-Tu_24} is the negative of ours, so the
Weyl relations agree with \eqref{eq:weyl} under \(\kappa=-\hbar\).

By \cite[Definition~2.5 and (2.9)]{Limits26}, the graph sum with one
input is obtained by applying \(\bar\iota\) to the connected tensors
of \(\kappa\log\mathcal D^{A,s}\). Since \(H\) is purely even,
\(\bar\iota\) acts by negative directional differentiation in the
coordinates above. Together with the factor \((-1)^g\) in
\eqref{eq:cei}, this gives, up to a scalar independent of \(\mathbf t\),
\[
 Z^{A,s}(\mathbf t;\hbar)=\mathcal D^{A,s}(\mathbf t;-\hbar).
\]

In the left action of \cite[Section~6.5]{Caldararu-Tu_24}, we have
\(P^{-1}\cdot s=sP\). The following is
\cite[Proposition~6.13]{Caldararu-Tu_24} in our conventions.

\begin{proposition}\label[proposition]{prop:CT}
Let \(s\) and \(s'=sP\) be two splittings of the noncommutative
Hodge filtration. Multiplication by \(P^{-1}\) preserves \(uH[[u]]\)
and induces an operator \(\widehat{P^{-1}}\) on the Fock space.
This operator fixes the vacuum and satisfies
\begin{equation}\label{eq:CT}
 Z^{A,s'}=\widehat{P^{-1}}Z^{A,s}.
\end{equation}
\end{proposition}

\section{Cohomological field theories and reconstruction}\label{sec:cohft}

The reconstruction formula for a semisimple CohFT involves two
operations on descendants, an \(R\)-matrix action and a translation.
We describe both operations on the multilinear forms \(F_{g,n}\)
and show that, in the variable \(z=-u\), the change of splitting in
\cref{prop:CT} induces the \(R\)-matrix action.

\subsection{CohFTs and topological parts}

Let \(V\) be a finite-dimensional complex vector space with a
nondegenerate symmetric pairing \(\eta\). For a basis \((v_a)\)
of \(V\), we denote by \((\eta^{ab})\) the inverse of the matrix
\((\eta(v_a,v_b))\) and put
\(\eta^{-1}=\sum_{a,b}\eta^{ab}v_a\otimes v_b\).
We recall the definition of a CohFT due to Kontsevich and Manin~\cite[Definition~6.1]{Kontsevich-Manin_94}, using the notation of Pandharipande
\cite[Definition~1]{Pandharipande_18}.

\begin{definition}\label[definition]{def:cohft}
A \emph{cohomological field theory} on \((V,\eta)\) is a collection
of \(S_n\)-equivariant linear maps
\[
 \Omega_{g,n}\colon V^{\otimes n}\longrightarrow H^*(\M_{g,n},\CC),
 \qquad 2g-2+n>0,
\]
satisfying the following two gluing axioms. Write
\(\mathbf x=(x_1,\ldots,x_n)\) and \(\mathbf x_I=(x_i)_{i\in I}\).

Let \(\xi_{\rm irr}\colon\M_{g-1,n+2}\to\M_{g,n}\) be the map
gluing the last two marked points. We require that
\begin{equation}\label{eq:nonsep}
 \xi_{\rm irr}^*\Omega_{g,n}(\mathbf x)
 =\sum_{a,b}\eta^{ab}\Omega_{g-1,n+2}(\mathbf x,v_a,v_b).
\end{equation}
For \(g_1+g_2=g\) and \(I\sqcup J=\{1,\ldots,n\}\), let
\(\xi_{I,J}\colon\M_{g_1,|I|+1}\times\M_{g_2,|J|+1}\to\M_{g,n}\)
be the map identifying the last marked points of the two curves.
We require that
\begin{equation}\label{eq:sep}
 \xi_{I,J}^*\Omega_{g,n}(\mathbf x)
 =\sum_{a,b}\eta^{ab}
       \Omega_{g_1,|I|+1}(\mathbf x_I,v_a)
       \boxtimes\Omega_{g_2,|J|+1}(\mathbf x_J,v_b).
\end{equation}
Here \(\boxtimes\) denotes the external product. Each axiom applies
whenever all the moduli spaces in the source of the corresponding
gluing map are defined in the stable range.

We say that \(\one\in V\) is a \emph{flat unit} of \(\Omega\) if
\begin{equation}\label{eq:unital}
 \Omega_{0,3}(x,y,\one)=\eta(x,y),\qquad
 \Omega_{g,n+1}(\mathbf x,\one)=\pi^*\Omega_{g,n}(\mathbf x),
\end{equation}
where \(\pi\colon\M_{g,n+1}\to\M_{g,n}\) forgets the last marking
and stabilizes the curve.
\end{definition}

For \(n\ge1\), the \emph{descendants} of \(\Omega\) are the
symmetric multilinear forms on \(V[z]\) defined by
\begin{equation}\label{eq:desc}
 F^\Omega_{g,n}(x_1z^{k_1},\ldots,x_nz^{k_n})
   =\int_{\M_{g,n}}\Omega_{g,n}(\mathbf x)\prod_{j=1}^n\psi_j^{k_j}.
\end{equation}
Since \(\dim_\CC\M_{g,n}=3g-3+n\), these forms are tame in the
sense of \cref{lem:tame}.

When \(\sum_i k_i=3g-3+n\), only the degree-zero part of
\(\Omega_{g,n}\) contributes to the integral. The gluing axioms
determine this part from \(\Omega_{0,3}\)
\cite[Sections~0.3--0.4]{Pandharipande_18}.

\begin{definition}\label[definition]{def:top}
The \emph{topological part} \(\omega\) of \(\Omega\) is the CohFT
obtained by projecting each \(\Omega_{g,n}\) to
\(H^0(\M_{g,n},\CC)=\CC\). The product on \(V\) is defined by
\begin{equation}\label{eq:product}
 \eta(x\cdot y,w)=\Omega_{0,3}(x,y,w).
\end{equation}
We say that \(\Omega\) is \emph{semisimple} if \((V,\cdot)\) is
isomorphic to a product of copies of \(\CC\).
\end{definition}

If \(\Omega\) has a flat unit \(\one\), then
\((V,\cdot,\eta,\one)\) is a commutative Frobenius algebra.
Indeed, associativity follows by evaluating \(\omega_{0,4}\)
at two different boundary points of \(\M_{0,4}\).

Suppose that \(\Omega\) is semisimple with flat unit \(\one\).
Let \(p_1,\ldots,p_N\) be the primitive idempotents of \(V\).
Since \(p_i\cdot p_j=\delta_{ij}p_i\), they are pairwise orthogonal
with respect to \(\eta\). Choosing a square root \(\ell_i\) of
\(\eta(p_i,p_i)\) for each \(i\), we obtain an orthonormal basis
\begin{equation}\label{eq:metric}
 \ell_i^2=\eta(p_i,p_i),\qquad e_i=p_i/\ell_i,\qquad
 \eta(e_i,e_j)=\delta_{ij},\qquad \one=\sum_{i=1}^N\ell_i e_i .
\end{equation}
To compute \(\omega_{g,n}\), we can evaluate it at a stable curve
obtained by gluing \(2g-2+n\) three-pointed rational curves.
By \eqref{eq:product}, \(\omega_{0,3}(e_i,e_j,e_k)\) vanishes
unless \(i=j=k\), in which case it equals \(\ell_i^{-1}\).
Since \(\eta^{-1}=\sum_i e_i\otimes e_i\), the gluing axioms force
the same index on all components. Hence
\begin{equation}\label{eq:diagonal}
 F^\omega_{g,n}(e_{i_1}z^{k_1},\ldots,e_{i_n}z^{k_n})
 =\begin{cases}
 \displaystyle\ell_i^{\,2-2g-n}
     \int_{\M_{g,n}}\prod_j\psi_j^{k_j},& i_1=\cdots=i_n=i,\\
 0,&\text{otherwise}.
 \end{cases}
\end{equation}

\subsection{The \texorpdfstring{\(R\)}{R}-matrix action and translation}

For stable graphs and the \(R\)-matrix action we use the conventions
of Pandharipande \cite[Section~1.1 and Definition~5]{Pandharipande_18}.

\begin{definition}\label[definition]{def:stable}
A \emph{stable graph} of type \((g,n)\) is a connected graph satisfying
\eqref{eq:genus}, with \(n\) legs labeled \(1,\ldots,n\).
All edges are undirected. Automorphisms preserve the genera of the
vertices and fix each leg.
\end{definition}

The data of a stable graph include neither a distinguished incoming
leg nor a choice of spanning tree. At each vertex
\(v\), the legs and half-edges correspond to the
\(n_v\) marked points on a curve of genus \(g_v\). Identifying
the two marked points corresponding to each edge gives the gluing map
\[
 \xi_G\colon\prod_v\M_{g_v,n_v}\longrightarrow\M_{g,n}.
\]
By \eqref{eq:genus}, the dimension of its source is
\begin{equation}\label{eq:dimension}
 \sum_v(3g_v-3+n_v)=3g-3+n-|E(G)|.
\end{equation}

\begin{figure}[htbp]
\centering
\begin{tikzpicture}[font=\small]
 \node[genus] (a) at (0,0) {\(0\)};
 \node[genus] (b) at (2,0) {\(1\)};
 \draw[curve] (-1,.62) node[left]{\(1\)}--(a)--(-1,-.62) node[left]{\(2\)};
 \draw[curve] (a)--node[tag,pos=.26,above]{\(z\)}node[tag,pos=.74,above]{\(w\)}(b)--(3,0) node[right]{\(3\)};
 \node at (1,-1.38) {\(\M_{0,3}\times\M_{1,2}\)};
 \node[genus] (c) at (7.5,-.13) {\(0\)};
 \draw[curve] (c) .. controls +(1.75,1.65) and +(-1.75,1.65) ..
      node[tag,pos=.19,right]{\(w\)}node[tag,pos=.81,left]{\(z\)}(c);
 \draw[curve] (6.28,.03) node[left]{\(1\)}--(c)--(8.72,.03) node[right]{\(3\)};
 \draw[curve] (c)--(7.5,-.87) node[right]{\(2\)};
 \node at (7.5,-1.38) {\(\M_{0,5}\)};
\end{tikzpicture}
\caption{The two types of gluing maps in \cref{def:cohft}
for \((g,n)=(1,3)\).}
\label{fig:stable}
\end{figure}
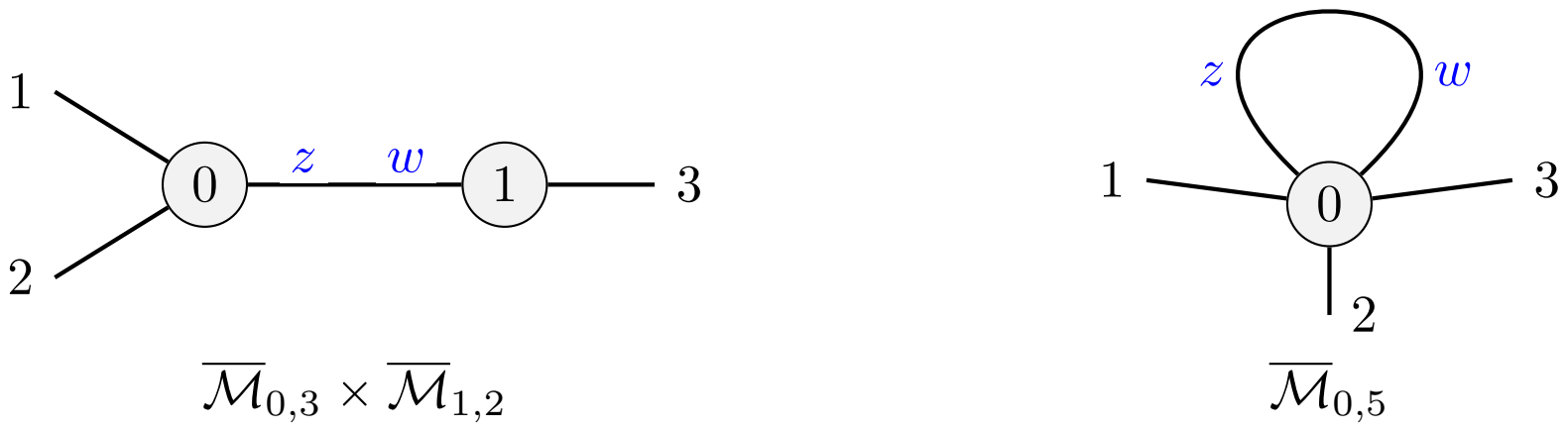

Both the descendants of a CohFT and the CEI are tame symmetric
multilinear forms. We therefore define the \(R\)-matrix action and
translation for any such collection \(F=\{F_{g,n}\}\) on \(V[z]\),
where \(2g-2+n>0\) and \(n\ge1\). For
\(\mathbf y=(y_1,\ldots,y_n)\in V[[z]]^n\), tameness ensures that
only finitely many coefficients of the \(y_j\) contribute to
\(F_{g,n}(\mathbf y)\).

\begin{definition}\label[definition]{def:action}
Let \(R=R(z)\in\End(V)[[z]]\) satisfy \(R(0)=I\) and the
symplectic condition \(R(z)R(-z)^*=I\). To define the
\emph{\(R\)-matrix action} \(\G_R\), we associate to each vertex \(v\)
of a stable graph \(G\) the form \(F_{g_v,n_v}\). At the \(j\)-th
leg we insert \(R(z)y_j(z)\). At the two ends of an edge we
insert the bivector
\begin{equation}\label{eq:edge}
 E_R(z,w)=
 \frac{\eta^{-1}-(R(z)\otimes R(w))\eta^{-1}}{z+w}
 \in (V\otimes V)[[z,w]].
\end{equation}
The symplectic condition implies that the numerator vanishes at
\(w=-z\). We denote the contribution of the graph \(G\) by
\(\operatorname{Cont}_G(F,R,\mathbf y)\) and put
\begin{equation}\label{eq:G}
 (\G_R F)_{g,n}(\mathbf y)=
 \sum_{[G]}\frac{\operatorname{Cont}_G(F,R,\mathbf y)}{|\Aut G|}.
\end{equation}
The sum is over isomorphism classes of stable graphs of type \((g,n)\).
\end{definition}

For example, put \(\widetilde y_j=R(z)y_j(z)\) and consider a term
\(az^k\otimes bw^\ell\) of \(E_R(z,w)\). The corresponding terms
in \eqref{eq:G} for the two graphs in \cref{fig:stable} are
\[
 F_{0,3}(\widetilde y_1,\widetilde y_2,az^k)
 F_{1,2}(bz^\ell,\widetilde y_3),\qquad
 \frac12 F_{0,5}(\widetilde y_1,\widetilde y_2,\widetilde y_3,az^k,bz^\ell).
\]
The factor \(1/2\) comes from interchanging the two ends of the loop.

In \cref{ex:M04}, inserting \(az^2\) at a fifth marked
point cancels the term \(-a\) from the \(R\)-matrix action. More
generally, we preserve the flat unit by first applying a suitable
translation in the sense of Pandharipande~\cite[Definition~6]{Pandharipande_18}.

\begin{definition}\label[definition]{def:translation}
For \(T=T(z)\in z^2V[[z]]\), the \emph{translation} by \(T\) is
given by inserting \(T\) at additional marked points,
\begin{equation}\label{eq:translation}
 (\T_T F)_{g,n}(\mathbf y)=
 \sum_{m\ge0}\frac{1}{m!}
 F_{g,n+m}(\mathbf y,\underbrace{T,\ldots,T}_{m}).
\end{equation}
\end{definition}

Both operations preserve tameness. Indeed, for \(y_j=x_jz^{k_j}\),
tameness at each vertex and~\eqref{eq:dimension} imply that a graph
\(G\) contributes only if \(\sum_j k_j\le 3g-3+n-|E(G)|\).
Since \(T\in z^2V[[z]]\), a nonzero term in~\eqref{eq:translation}
requires \(\sum_j k_j+2m\le 3g-3+n+m\). Thus only finitely many
terms contribute to either formula.

\subsection{Reconstruction and the change of splitting}

We recall Teleman's theorem \cite[Theorem~2]{Teleman_12} in the form
of \cite[Theorem~7]{Pandharipande_18}.

\begin{theorem}[Givental--Teleman reconstruction]\label{thm:teleman}
Let \(\Omega\) be a semisimple CohFT with flat unit \(\one\) and
topological part \(\omega\). There exists a unique symplectic
matrix \(R(z)=I+O(z)\) which reconstructs \(\Omega\) from \(\omega\)
as a CohFT with flat unit. In particular, the descendants of \(\Omega\) satisfy
\begin{equation}\label{eq:reconstruct}
 F^\Omega=\G_R\T_{T_R} F^\omega,\qquad
 T_R(z)=z\bigl(\one-R(z)\one\bigr).
\end{equation}
\end{theorem}

Following Pandharipande, Pixton and Zvonkine
\cite[Proposition~2.12 and Definition~2.13]{Pandharipande-Pixton-Zvonkine_15}, we call
\(\G_R\T_{T_R}\) the \emph{unit-preserving \(R\)-matrix action}.
Our \(R\) is the inverse of theirs. Since we apply the translation
first, \(T_R\) is their \(T_b\).

To obtain \eqref{eq:reconstruct} from the reconstruction of \(\Omega\),
we apply the projection formula. Pulling back the \(\psi\)-classes
under the maps forgetting the additional markings introduces boundary
terms. Since \(T_R(z)=O(z^2)\), these terms vanish for dimension
reasons, as in the proof of
\cite[Proposition~2.9]{Pandharipande-Pixton-Zvonkine_15}.

C\u{a}ld\u{a}raru and Tu \cite[Proposition~6.13]{Caldararu-Tu_24} proved the
compatibility of CEI with the Givental group action. We derive
the stable graph formula from \cref{prop:CT} in our convention
\(z=-u\). Compare Shen and Tu \cite[Section~7.3.2]{Shen-Tu_26}.

\begin{proposition}\label[proposition]{prop:wick}
Let \(s\) and \(sP\) be two splittings for \(A\). Under an
isometric identification of \(H=\HH_\bullet(A)[1]\) with \(V\),
we have
\begin{equation}\label{eq:wick}
 F^{A,sP}=\G_R F^{A,s},\qquad R(z)=P(-z).
\end{equation}
\end{proposition}

\begin{proof}
By \eqref{eq:CT}, the change of splitting acts on the potential by
\(\widehat{P^{-1}}\). We apply \cite[Proposition~7.3]{Givental_01a}
with \(Q(z)=P(-z)^{-1}=R(z)^{-1}\) as the symplectic transformation
and \(q=\mathbf t\), without a dilaton shift. The substitution
\(q\mapsto Q^{-1}q\) gives \(R(z)\) on each leg.
Substituting \((-z,-w)\) for \((w,z)\) in Givental's formula for
the quadratic differential operator cancels the factor
\((-1)^{k+\ell}\) and gives
\[
 \sum_{k,\ell\ge0}V_{k\ell}z^kw^\ell
 =\frac{I-Q(-z)^*Q(-w)}{z+w}
 =\frac{I-R(z)R(w)^*}{z+w},
\]
where the last equality follows from symplecticity. Raising the
second index with \(\eta^{-1}\) gives the edge bivector \(E_R(z,w)\)
in~\eqref{eq:edge}.
The logarithm in \eqref{eq:Z} selects the connected stable graphs
in \eqref{eq:G}, giving~\eqref{eq:wick}.
\end{proof}

By \eqref{eq:wick}, changing the splitting from \(s_0\) to \(s_0R(-u)\)
realizes the \(R\)-matrix action in \eqref{eq:reconstruct}. To prove
\cref{thm:main}, it remains to realize the translation. We seek a
cyclic \(A_\infty\)-algebra \(A\) with a reference splitting \(s_0\)
such that, under an isometry \(V\simeq\HH_\bullet(A)[1]\),
\[
 F^{A,s_0}=\T_{T_R}F^\omega.
\]

\section{Cyclic models and Calabi--Yau classes}\label{sec:models}

Fix a semisimple CohFT \(\Omega\) on \((V,\eta)\) with flat unit \(\one\).
We use the orthonormal basis \(e_i=p_i/\ell_i\) of~\eqref{eq:metric}.
Given \(\Gamma(u)\in V[[u]]\) with \(\Gamma(0)=\one\), we construct
a cyclic \(A_\infty\)-algebra \(A_\Gamma\) together with an isometry
\(\iota_\Gamma\) and a reference splitting \(s_{\Gamma,I}\),
\[
 V\xrightarrow{\ \iota_\Gamma\ }\HH_\bullet(A_\Gamma)[1]
 \xrightarrow{\ s_{\Gamma,I}\ }\HC^-(A_\Gamma).
\]
Extending both maps by \(\CC[[u]]\)-linearity gives the isomorphism
\[
 h_\Gamma=s_{\Gamma,I}\circ\iota_\Gamma\colon
 V[[u]]\xrightarrow{\sim}\HC^-(A_\Gamma).
\]
We choose the higher multiplications so that \(h_\Gamma\) sends
\(\Gamma(u)\) to the class of the trace \(\Xi_{A_\Gamma}\).
In \cref{sec:proof} we show that this gives the translation by
\(z(\one-\Gamma(-z))\). We begin in rank one.

\subsection{Cyclic \texorpdfstring{\(A_\infty\)}{A∞}-structures on the Clifford algebra}

\begin{definition}\label[definition]{def:cl}
Fix \(\lambda\in\CC^\times\). For an even power series
\(W(x)=\sum_{r\ge2}W_r x^r\) with \(W_2\ne0\), let \(A_W\) be
the cyclic \(A_\infty\)-algebra on \(\CC 1\oplus\CC\eps\), where
\(1\) is the strict unit and \(\eps\) is odd. The structure maps
and the cyclic pairing are given by
\begin{equation}\label{eq:potential}
 \begin{aligned}
 m_1&=0,\qquad m_r(\eps^{\otimes r})=W_r1 \quad(r\ge2),\\
 c(1,\eps)&=-c(\eps,1)=\lambda,\qquad
 c(1,1)=c(\eps,\eps)=0.
 \end{aligned}
\end{equation}
We call \(W\) the \emph{potential} of \(A_W\) and \(\lambda\)
the \emph{weight} of its cyclic pairing.

We write \(\Cl=A_{x^2/2}\) for the \emph{Clifford algebra} on one
odd generator (see, for example, \cite[Example~3.11]{Amorim-Tu_22}).
In this case,
\[
 m_2(\eps,\eps)=\tfrac12 1,\qquad m_r=0\quad(r\ne2).
\]
\end{definition}

It follows directly from \eqref{eq:unit} and \eqref{eq:potential}
that the above operations satisfy the \(A_\infty\)-relations and
that \(c\) is cyclic.

\begin{lemma}\label[lemma]{lem:change}
Let \(W\) be as in \cref{def:cl}. Then there exists
an odd power series \(f(x)=\sum_{r\ge1}f_rx^r\) with \(f_1\ne0\)
such that
\[
 W(f(x))=\frac{x^2}{2}.
\]
For any such \(f\), the maps
\begin{equation}\label{eq:change}
 \Phi_{f,r}(\eps^{\otimes r})=f_r\eps,\qquad r\ge1,
\end{equation}
extended by strict unitality, define an \(A_\infty\)-isomorphism
\(\Phi_f\colon\Cl\to A_W\).
\end{lemma}

\begin{proof}
Take
\[
 f^{-1}(x)=x\sqrt{\frac{2W(x)}{x^2}}
          =x\sqrt{2W_2+2W_4x^2+\cdots}.
\]
Since \(W_2\ne0\), the square root is an even power series with
nonzero constant term. Thus \(f^{-1}\) is odd with nonzero linear
term and has an odd compositional inverse \(f\). Substituting
\(f(x)\) for \(x\) in \(2W(x)=(f^{-1}(x))^2\) gives \(2W(f(x))=x^2\).

Applying \(\Phi_{f,r}\) to consecutive blocks of \(\eps^{\otimes n}\)
and then multiplying in \(A_W\) gives
\[
 \sum_{k\ge2}\ \sum_{\substack{r_1+\cdots+r_k=n\\ r_i\ge1}}
 W_k f_{r_1}\cdots f_{r_k}\,1
 =\bigl([x^n]W(f(x))\bigr)1 .
\]
In the other order, \(m_2(\eps,\eps)=\tfrac12 1\) in \(\Cl\).
For \(r>1\), \(\Phi_{f,r}\) vanishes whenever one of its inputs
is the unit. Thus the morphism equations are equivalent to
\(W(f(x))=x^2/2\).
Composition of such maps is given by substitution of series,
so the coefficients of \(f^{-1}\) give the inverse isomorphism.
\end{proof}

Since the Clifford algebra is separable, \cref{lem:change} implies
that \(A_W\) is smooth. The isomorphism \(\Phi_f\) need not be
cyclic, even when \(f'(0)=1\).

\subsection{The reference splitting}

Amorim and Tu \cite[Lemma~6.4]{Amorim-Tu_22} give a canonical splitting
\(s_{\rm can}\) for \(\Cl\). We transport it to \(A_W\) via
\(\Phi_f\) and obtain
\[
 s_f=(\Phi_f)_*\circ s_{\rm can}\circ(\Phi_f)_*^{-1}
 \colon \HH_\bullet(A_W)[1]\longrightarrow\HC^-(A_W).
\]
We call \(s_f\) the \emph{reference splitting}. As in
\cref{sec:split}, every splitting has the form \(s_fP(u)\).

Write \(X_j^0=\eps|\eps^j\) and \(Y_j^0=1|\eps^j\) on the
unshifted complex for \(j\ge0\), where \(\eps^j=\eps^{\otimes j}\).
On \(L\) we choose the basis
\[
 X_j=\sigma_1 X_j^0,\qquad Y_j=-\sigma_1 Y_j^0 .
\]
The \(X_j\) are even and the \(Y_j\) are odd. The sign in \(Y_j\)
accounts for the shift of both \(b\) and \(B\).
For \(X(x)=\sum_{j\ge0}X_jx^j\) and \(Y(x)=\sum_{j\ge0}Y_jx^j\),
a direct computation gives
\begin{equation}\label{eq:words}
 bX(x)=W'(x)Y(x),\qquad BX(x)=Y'(x),\qquad bY(x)=BY(x)=0.
\end{equation}
Since \(bX_0=0\) and \(bX_j\) has leading term \(2W_2Y_{j-1}\ne0\)
for \(j\ge1\), we have \(H=\CC\cdot[X_0]=\CC\cdot[\eps]\).

Thus \(s_f\) is determined by the image of \([\eps]\).
Write \([\eps]_{\Cl}\) for the corresponding generator on \(\Cl\).
By Amorim and Tu \cite[Appendix~B]{Amorim-Tu_22}, \(s_{\rm can}([\eps]_{\Cl})\)
is represented by the cycle
\[
 h_{\id}=\sum_{j\ge0}(-1)^j(2j-1)!!\,u^j X_{2j}.
\]
This is the case \(n=1\), \(k=0\) of
\cite[Proposition~2.10]{Caldararu-Li-Tu_21}.

To compute the image of \(h_{\id}\) under \((\Phi_f)_*\), it is
convenient to introduce the linear map \(\Gauss_u\colon\CC[[x]]\to\CC[[u]]\)
given by
\begin{equation}\label{eq:gauss}
 \Gauss_u(x^{2j})=(-1)^j(2j-1)!!\,u^j,\qquad
 \Gauss_u(x^{2j+1})=0,\qquad (-1)!!=1 .
\end{equation}
Extending \(\Gauss_u\) coefficientwise to \(L\)-valued power series,
we have \(h_{\id}=\Gauss_u(X(x))\).

\begin{proposition}\label[proposition]{prop:column}
The reference splitting \(s_f\colon H\to\HC^-\) is given by
\begin{equation}\label{eq:column}
 s_f([\eps])=\frac{[h_f]}{f'(0)},\qquad
 h_f=\Gauss_u\bigl(f'(x)X(f(x))\bigr)\in L_+ .
\end{equation}
The class \([h_f]\) generates \(\HC^-\) over \(\CC[[u]]\) and
satisfies \(K([h_f],[h_f])=1\).
\end{proposition}

\begin{proof}
Since \((\Phi_f)_*[\eps]_{\Cl}=f'(0)[\eps]\), the definition of \(s_f\) gives
\[
 f'(0)\,s_f([\eps])=(\Phi_f)_*s_{\rm can}([\eps]_{\Cl})
 =[(\Phi_f)_*h_{\id}].
\]

Write \(X^{\Cl}(x)\) for the series \(X(x)\) on \(\Cl\).
In the formula for \((\Phi_f)_*X_j^{\Cl}\), the leading \(\eps\) can occupy
any of the \(r\) positions in a cyclic block of length \(r\).
This block contributes \(\sum_{r\ge1}rf_rx^{r-1}=f'(x)\) and
each other block contributes \(f(x)\). Hence
\[
 (\Phi_f)_*X^{\Cl}(x)=f'(x)\sum_{k\ge0}X_k f(x)^k=f'(x)X(f(x)).
\]
Since \((\Phi_f)_*\) acts on the coefficients and \(\Gauss_u\)
on the powers of \(x\), we obtain
\[
 \begin{aligned}
 (\Phi_f)_*h_{\id}
 &= (\Phi_f)_*\Gauss_u\bigl(X^{\Cl}(x)\bigr)\\
 &= \Gauss_u\bigl((\Phi_f)_*X^{\Cl}(x)\bigr)\\
 &= \Gauss_u\bigl(f'(x)X(f(x))\bigr)\\
 &= h_f.
 \end{aligned}
\]
This proves~\eqref{eq:column}. Since \(h_f\equiv f'(0)X_0\pmod u\),
its class generates \(\HC^-\) over \(\CC[[u]]\).

By \cite[Lemma~6.2 and Example~6.9]{Amorim-Tu_22}, we have
\(\eta([\eps]_{\Cl},[\eps]_{\Cl})=1\). Since \(s_{\rm can}\) is a splitting,
\(K([h_{\id}],[h_{\id}])=1\). By Sheridan \cite[Proposition~5.34]{Sheridan_19},
\((\Phi_f)_*\) preserves the higher residue pairing, so
\(K([h_f],[h_f])=1\).
\end{proof}

\subsection{The Calabi--Yau class in rank one}\label{sec:rank-one-class}

By \cref{prop:column}, \([h_f]\) is a \(\CC[[u]]\)-basis
of \(\HC^-(A_W)\). Write \(\Xi_{A_W}=\gamma(u)[h_f]\). For fixed $\lambda$, the following proposition gives $\gamma$ in terms of $f$ and conversely.

\begin{proposition}\label[proposition]{prop:inverse}
Let \(f(x)=\sum_{j\ge0}f_{2j+1}x^{2j+1}\) and
\(W(f(x))=x^2/2\) as in \cref{lem:change}. Then
\[
 \gamma(u)=\lambda\sum_{j\ge0}(2j+1)!!\,f_{2j+1}u^j.
\]
Conversely, given any \(\gamma(u)\) with \(\gamma(0)\ne0\),
we obtain \(\Xi_{A_W}=\gamma(u)[h_f]\) by taking
\begin{equation}\label{eq:inverse}
 f(x)=\sum_{j\ge0}
 \frac{[u^j]\gamma(u)}{\lambda(2j+1)!!}\,x^{2j+1},
 \qquad W(x)=\tfrac12(f^{-1}(x))^2 .
\end{equation}
\end{proposition}

\begin{proof}
Let \(q_j\) be the image of \(u^{-j}[h_f]\) in
\(\HC=\HP/u\HC^-\) for \(j\ge0\). Since \(K([h_f],[h_f])=1\)
and the involution \(u\mapsto -u\) acts on the first argument,
\[
 E(\Xi_{A_W},q_j)=[u^0]\bigl(\gamma(-u)u^{-j}\bigr)
 =(-1)^j[u^j]\gamma(u).
\]
By \eqref{eq:duality}, the same pairing equals \(\tau_{A_W}(q_j)\).
By definition, this trace is \(\lambda\) times the coefficient of
\(X_0\) in the constant term of \(u^{-j}h_f\). In \eqref{eq:column}
the coefficient of \(X_0\) in \(h_f\) is \(\Gauss_u(f')\). Hence
\begin{equation}\label{eq:moments}
 \tau_{A_W}(q_j)=\lambda [u^j]\Gauss_u(f')
 =(-1)^j\lambda(2j+1)!!\,f_{2j+1},
\end{equation}
where we used \eqref{eq:gauss} in the last equality. Canceling
\((-1)^j\) gives the formula for \(\gamma\). Conversely,~\eqref{eq:inverse} gives \(f'(0)=\gamma(0)/\lambda\ne0\), so
\(f\) has a compositional inverse.
\end{proof}

\smallskip
\noindent\emph{Remark.}
We use the \(A_\infty\)-isomorphism \(\Phi_f\) of \cref{lem:change}
to identify \(A_W\) with \(\Cl\). Under this identification the
reference splitting is always \(s_{\rm can}\), whereas the class
of the trace is given by
\[
 (\Phi_f)_*^{-1}\Xi_{A_W}=\gamma(u)[h_{\id}].
\]
If we fix \(\lambda\) and take \(f'(0)=1\), then \(\gamma(0)=\lambda\).
Thus by \cref{prop:inverse}, varying \(m_4,m_6,\ldots\) while keeping
\(m_2\) and \(c\) fixed gives every strong Calabi--Yau class on
\(\Cl\) lifting the weak Calabi--Yau class \(\lambda[\eps]_{\Cl}\).
\smallskip

In \cref{ex:M04},
\(\lambda=1\) and \(R(z)=1-az+O(z^2)\). As in \eqref{eq:choice},
we take \(\gamma(u)=R(-u)=1+au+O(u^2)\). By \eqref{eq:inverse},
\[
 f(x)=x+\frac a3x^3+O(x^5),\qquad
 W(x)=\frac{x^2}{2}-\frac a3x^4+O(x^6).
\]
Thus \(m_2(\eps,\eps)=\tfrac12 1\) is unchanged and
\(m_4(\eps^{\otimes4})=-\tfrac a3 1\). We will see in
\cref{sec:proof} how this term gives the insertion
\(az^2\) at the fifth marked point.

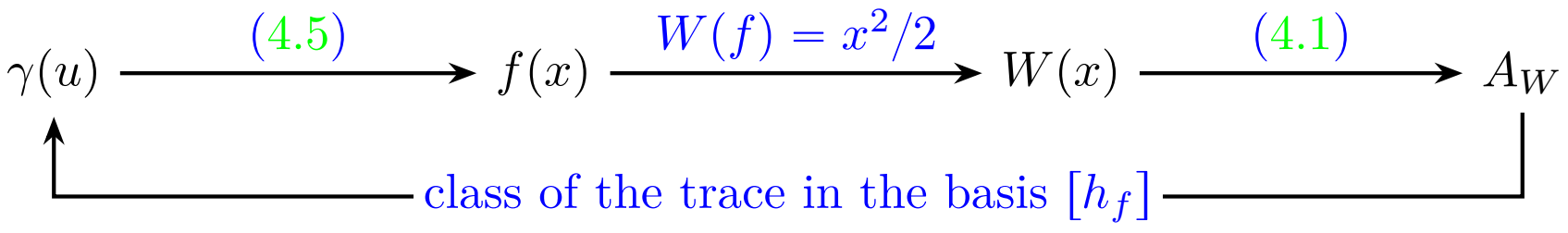
\begin{figure}[htbp]
\centering
\begin{tikzpicture}[font=\small]
 \node (lift) at (0,0) {\(\gamma(u)\)};
 \node (f) at (3.5,0) {\(f(x)\)};
 \node (w) at (7.2,0) {\(W(x)\)};
 \node (A) at (10.5,0) {\(A_W\)};
 \draw[arrow] (lift)--node[tag,above]{\eqref{eq:inverse}}(f);
 \draw[arrow] (f)--node[tag,above]{\(W(f)=x^2/2\)}(w);
 \draw[arrow] (w)--node[tag,above]{\eqref{eq:potential}}(A);
 \draw[arrow] (A.south)--++(0,-.6) -|
   node[pos=.25,tag]{class of the trace in the basis \([h_f]\)} (lift.south);
\end{tikzpicture}
\caption{Recovering the higher products from the class of the trace.}%
\label{fig:model}
\end{figure}

For the family \(A_{W_t}\), let \(\nabla^{\mathrm{GGM}}\) denote the
Getzler--Gauss--Manin connection \cite[Section~3]{Getzler_93}.
The following lemma shows that \([h_{f_t}]\) is horizontal. Hence
\[
 \nabla^{\mathrm{GGM}}_{\partial_t}\Xi_{A_{W_t}}
 =(\partial_t\gamma_t(u))[h_{f_t}].
\]

\begin{lemma}\label[lemma]{lem:horizontal}
Let \(f=f_t\) be a family of odd power series over \(\CC[[t]]\)
with \(f_t'(0)\) invertible and \(W_t(f_t(x))=x^2/2\).
The class \([h_{f_t}]\) in \(\HP\) is
horizontal for the Getzler--Gauss--Manin connection.
\end{lemma}

\begin{proof}
Let \(m=(m_r)_{r\ge1}\) denote the \(A_\infty\)-structure of
\(A_{W_t}\) and write a dot for \(\partial_t\).
Following Shen and Tu \cite[(6.1)--(6.2)]{Shen-Tu_26}, we write
\(B\{\varphi\}\) and \(b\{\varphi\}\) for Getzler's operators
on Hochschild chains associated to a Hochschild cochain \(\varphi\).
Here we take \(\varphi=\dot m=(\partial_t m_r)_{r\ge1}\).
With the sign convention of \cite[(6.5)]{Shen-Tu_26},
the connection on periodic chains is given by
\[
 \nabla^{\mathrm{GGM}}_{\partial_t}
 =\partial_t-B\{\dot m\}-u^{-1}b\{\dot m\}.
\]
Since \(\dot m_r(\eps^{\otimes r})=\dot W_r1\), every term in
\(B\{\dot m\}\) has a unit in a bar slot and hence vanishes.
For each $2\le r\le j$, at most one term involving $\dot m_r$ applies it to the
last \(r\) bar entries and then applies \(m_2\) to the result
and the leading entry, in that order. This gives
\(m_2(\dot W_r1,a_0)=\dot W_r a_0\).
All the bar entries have degree zero in \(A_W[1]\), so there is
no further sign. Thus for \(Z_j=X_j\) or \(Y_j\) we have
\begin{equation}\label{eq:cap}
 b\{\dot m\}Z_j=\sum_{r=2}^j\dot W_r Z_{j-r},\qquad
 b\{\dot m\}Z(x)=\dot W(x)Z(x).
\end{equation}

Differentiating \(W(f(x))=x^2/2\) with respect to \(x\) and \(t\)
gives \(W'(f)f'=x\) and \(\dot W(f)+W'(f)\dot f=0\). In
particular, \(f'\dot W(f)=-x\dot f\). Using
\(\Gauss_u(xp)=-u\Gauss_u(p')\), which follows from~\eqref{eq:gauss}, we obtain
\begin{equation}\label{eq:horizontal}
 \begin{aligned}
 \partial_t h_f
 &=\Gauss_u\bigl(\partial_x(\dot f X(f))\bigr)
 =-u^{-1}\Gauss_u\bigl(x\dot f X(f)\bigr)\\
 &=u^{-1}\Gauss_u\bigl(f'\dot W(f)X(f)\bigr)
 =u^{-1}b\{\dot m\}h_f.
 \end{aligned}
\end{equation}
Thus \(\nabla^{\mathrm{GGM}}_{\partial_t}h_f=0\).
\end{proof}

\subsection{Products of Clifford algebras}

By \eqref{eq:diagonal}, for insertions \(e_i z^{k_1},\ldots,e_i z^{k_n}\),
only the \(e_i\)-component of \(T_R(z)\) contributes at each additional
marking. Thus we can realize the translation one factor at a time. The
\(R\)-matrix may mix the factors, so we change the splitting only
after taking the product.

Write \(\one=\sum_i\ell_i e_i\) as in \eqref{eq:metric}. Given
\(\Gamma(u)=\sum_i\Gamma_i(u)e_i\) with \(\Gamma_i(0)\ne0\),
apply \cref{prop:inverse} with \(\lambda=\ell_i\) and
\(\gamma=\Gamma_i\) to obtain \(f_i\) and \(W_i\). Put
\begin{equation}\label{eq:algebra}
 A_\Gamma=\prod_{i=1}^N A_{W_i},\qquad
 1_{A_\Gamma}=(1,\ldots,1),\qquad c=\bigoplus_i c_i .
\end{equation}
The products are defined componentwise. By \cref{lem:change},
\(A_\Gamma\) is \(A_\infty\)-isomorphic to a product of copies of
\(\Cl\) and hence is smooth. By \eqref{eq:inverse},
\(f_i'(0)=\Gamma_i(0)/\ell_i\). In \cref{thm:main} we take
\(\Gamma(0)=\one\), so \(f_i'(0)=1\) and \(m_2\) is unchanged.
On the auxiliary factors in \cref{prop:single} we allow
\(\Gamma_i(0)\), and hence \(m_2\), to vary while keeping \(\ell_i\) fixed.

\begin{lemma}\label[lemma]{lem:blocks}
The projections \(A_\Gamma\to A_{W_i}\) induce orthogonal decompositions
\[
 H(A_\Gamma)\simeq\bigoplus_i H(A_{W_i}),\qquad
 \HC^-(A_\Gamma)\simeq\bigoplus_i\HC^-(A_{W_i}).
\]
In these coordinates \(\Xi_{A_\Gamma}=\sum_i\Xi_{A_{W_i}}\) and,
in families, \(\nabla^{\mathrm{GGM}}\) acts componentwise.
\end{lemma}

\begin{proof}
Let \(L_i=C_\bullet^{\rm red}(A_{W_i})[1]\). Lifting each entry
in the \(i\)-th factor shows that \(p=(\pr_i)_i\colon L\to\bigoplus_i L_i\)
is surjective.

For Hochschild homology, the maps \(\Phi_{f_i}\) reduce us to
\(\Cl^N\). As in \cite[Lemma~6.3]{Amorim-Tu_22}, separability reduces the
calculation to taking the quotient by graded commutators in each factor.
Since \(p\) commutes with \(B\), the \(u\)-adic filtration gives the
decomposition for \(\HC^-\). Inverting \(u\) and passing to the
quotient by \(u\HC^-\) give those for \(\HP\) and \(\HC\).

Each cyclic tensor is a sum over the factors. Since
\(c^{-1}=\sum_i c_i^{-1}\), each edge joins two vertices in the
same factor. By connectedness of the pairing cylinder,
\[
 \eta_L(q,r)=\sum_i\eta_{L_i}(\pr_iq,\pr_ir).
\]
Thus \(K\) also splits. The formula for \(\Xi_{A_\Gamma}\) follows
from \eqref{eq:duality} and \(\tau_{A_\Gamma}=\sum_i\tau_{A_{W_i}}\circ\pr_i\).

In a family \(p\) is constant and commutes with Getzler's operators
in \cite[Section~6.1]{Shen-Tu_26}.
\end{proof}

To compare the CEI of \(A_\Gamma\) with the descendants of \(\Omega\),
consider the maps
\begin{equation}\label{eq:frame}
 \begin{aligned}
 \iota_\Gamma\colon V&\longrightarrow H,
 &e_i&\longmapsto f_i'(0)[\eps_i],\\
 h_\Gamma\colon V[[u]]&\longrightarrow\HC^-,
 &e_i&\longmapsto [h_{f_i}].
 \end{aligned}
\end{equation}
By \cref{prop:column}, both maps are isometries and
\(h_\Gamma\) reduces to \(\iota_\Gamma\) modulo \(u\). The reference
splitting \(s_{\Gamma,I}=\bigoplus_i s_{f_i}\) is given by
\[
 s_{\Gamma,I}(\iota_\Gamma(e_i))=h_\Gamma(e_i)=[h_{f_i}].
\]
We now use \eqref{eq:frame} to identify \(H\) with \(V\) and
\(\HC^-\) with \(V[[u]]\). Then \(s_{\Gamma,I}\) is the inclusion
of constant series. As in \cref{sec:split}, every splitting
\(s_{\Gamma,P}\) is given by a unique symplectic matrix \(P(u)=I+O(u)\).
In these coordinates, by \cref{prop:inverse} and
\cref{lem:blocks}, we have
\begin{equation}\label{eq:model}
 s_{\Gamma,I}(x)=x,\qquad s_{\Gamma,P}(x)=P(u)x,\qquad
 \Xi_{A_\Gamma}=\Gamma(u),\qquad
 \phi_{A_\Gamma}=\Gamma(0).
\end{equation}
By \cref{def:trace}, \(s_{\Gamma,P}\) is compatible
with the trace if and only if \(P(u)\Gamma(0)=\Gamma(u)\).
Thus the reference splitting is compatible precisely when \(\Gamma\)
is constant. For \(\Gamma(0)=\one\) and \(P(u)=R(-u)\), compatibility
of \(s_{\Gamma,P}\) amounts to \(\Gamma(u)=R(-u)\one\) as in
\eqref{eq:choice}.

We extend \(\iota_\Gamma\) coefficientwise to \(V[[z]]\).
For \(y_1,\ldots,y_n\in V[[z]]\), we define the CEI
\(F_{\Gamma,P}\) in these coordinates by
\[
 (F_{\Gamma,P})_{g,n}(y_1,\ldots,y_n)
 =F^{A_\Gamma,s_{\Gamma,P}}_{g,n}
   \bigl(\iota_\Gamma(y_1),\ldots,\iota_\Gamma(y_n)\bigr).
\]
By \cref{prop:wick},
\begin{equation}\label{eq:base-change}
 F_{\Gamma,P}=\G_{P(-z)}F_{\Gamma,I}.
\end{equation}

The next lemma allows us to compute \(F_{\Gamma,I}\) in rank one.

\begin{lemma}\label[lemma]{lem:factor-cei}
At the reference splitting \(s_{\Gamma,I}\), the CEI of \(A_\Gamma\)
vanish if two insertions lie in different factors. On the \(i\)-th
factor they agree with the CEI of \((A_{W_i},s_{f_i})\).
\end{lemma}

\begin{proof}
Choose lifts \(S^{(i)}\) of \(s_{f_i}\) and put \(S'=\bigoplus_i S^{(i)}\).
We first lift \(s_{\Gamma,I}\) to \(S=\sum_{j\ge0}S_ju^j\) with
\[
 DS=Sb,\qquad pS=S'p.
\]
By \cref{lem:blocks}, \(p\) is a surjective quasi-isomorphism.
Choose an odd map \(h\) on \(\ker p\) with \(bh+hb=I\). In a formal family
we transport \(h\) from \(\Cl^N\) via \(\prod_i\Phi_{f_i}\).

Set \(S_0=I\). For \(j\ge1\), choose an even \(T_j\) with
\(pT_j=[u^j](S'p)\) and put
\[
 E_j=[b,T_j]+BS_{j-1},\qquad S_j=T_j-hE_j.
\]
Indeed, \(pE_j=0\) since \(DS'=S'b\), and
\([b,E_j]=-B[b,S_{j-1}]=0\) by induction and \(B^2=0\).
Hence \([b,hE_j]=E_j\), giving \([b,S_j]=-BS_{j-1}\).

Now \(S^{\pm1}\), \(U_S\) and \(\Theta\) commute with the projections.
By \cref{lem:blocks}, \(H_S=\sum_i\pr_i^*H_{S^{(i)}}\),
so we may take \(\delta=\sum_i\pr_i^*\delta_i\). Since the pairing
\(E\) at the outgoing legs also factors through \(p\), we can
project the outputs at every vertex before contracting the graph.

At each vertex of \(G\), consider the connected black and white
graphs of \cite[Appendix~B]{Amorim-Tu_22} and \cite[Section~2.3]{Shen-Tu_26}.
As for the pairing cylinder, projecting the outputs forces a common
index \(i\) on all inputs and outputs. With no outputs we sum over
\(i\). The edge operators in \eqref{eq:edge-table} preserve this
index, so it is constant on \(G\). Thus for \(y_j\in H[z]\),
\eqref{eq:cei} gives
\[
 F^{A_\Gamma,s_{\Gamma,I}}_{g,n}(y_1,\ldots,y_n)
 =\sum_i F^{A_{W_i},s_{f_i}}_{g,n}(\pr_i y_1,\ldots,\pr_i y_n).
 \qedhere
\]
\end{proof}

For \(\Gamma=\one\), \eqref{eq:inverse} gives \(f_i(x)=x\) and
\(W_i(x)=x^2/2\) for every \(i\).

\begin{proposition}\label[proposition]{prop:point}
For \(\Gamma(u)=\one\), the CEI at the reference splitting
give the descendants of \(\omega\),
\begin{equation}\label{eq:point}
 F_{\one,I}=F^\omega .
\end{equation}
\end{proposition}

\begin{proof}
By \cref{lem:factor-cei}, it suffices to consider a single Clifford
algebra of weight \(\ell_i\) with its canonical splitting. We follow
the computation of Amorim and Tu
\cite[Theorem~6.6 and Example~6.8]{Amorim-Tu_22}. We indicate how the
signs cancel under the conventions of \cref{sec:cei} but omit the
detailed verification.

Only the graph with one vertex and no edges contributes. The circle
actions at the markings and the choice of one incoming marking
contribute \((-1)^{\sum_j k_j}\) and \((-1)^{n-1}\), respectively.
The third sign is the overall factor \((-1)^g\) in \eqref{eq:cei}.
Since a nonzero contribution requires
\(\sum_j k_j=3g-3+n\), the product of the three signs is
\[
 (-1)^{\sum_j k_j+n-1+g}=(-1)^{4g-4+2n}=1.
\]
The unit on the \(i\)-th factor is \(\ell_i e_i\) and
\(\eta(e_i,e_i)=1\), so the topological part contributes
\(\ell_i^{2-2g-n}\). This gives \eqref{eq:diagonal} on each factor
and proves the proposition.
\end{proof}

\section{The translation and the proof of the theorem}\label{sec:proof}

\cref{prop:point} gives \(F_{\one,I}=F^\omega\).
We now establish the translation formula
\[
 F_{\Gamma,I}=\T_{\,z(\one-\Gamma(-z))}F^\omega,
 \qquad \Gamma(0)=\one.
\]
A related translation formula was previously obtained by Junwu Tu
in unpublished notes \cite{TuTranslation}.

The divisor equation of Shen and Tu expresses a derivative of the
CEI as an insertion at an additional marking. It requires a splitting
compatible with the trace. By \eqref{eq:model}, the reference
splitting satisfies this condition only when \(\Gamma\) is constant
in \(u\). We therefore apply the divisor equation at a compatible
splitting and use \cref{prop:wick} to return to the
reference splitting.

\subsection{The divisor equation at the reference splitting}

Consider the family \(A_{\Gamma_t}\) of
\cref{sec:models} over \(\CC[[t]]\). We vary the products
while keeping the underlying graded vector space, the strict unit
and the cyclic pairing fixed. We write a dot for \(\partial_t\).
The insertions \(\mathbf y=(y_1,\ldots,y_n)\) are fixed in
\(V[[z]]\), although their images under \(\iota_{\Gamma_t}\)
may vary with \(t\). In the conventions of \cref{sec:cei},
the divisor equation of Shen and Tu \cite[Theorem~6.5, (6.12)--(6.13)]{Shen-Tu_26}
has the following consequence.

\begin{corollary}\label[corollary]{cor:compatible}
Let \(P(u)=I+O(u)\) be a symplectic matrix independent of \(t\).
Write \(\phi_t=\sum_i\phi_{t,i}e_i\in V[[t]]\), where each
\(\phi_{t,i}\) is a unit in \(\CC[[t]]\), and set
\(\Gamma_t(u)=P(u)\phi_t\). Then for \(n\ge1\) and \(2g-2+n>0\),
\begin{equation}\label{eq:compatible}
 \frac{\partial}{\partial t}(F_{\Gamma_t,P})_{g,n}(\mathbf y)
 =(F_{\Gamma_t,P})_{g,n+1}(\mathbf y,-z\dot\phi_t).
\end{equation}
\end{corollary}
\begin{proof}
By \eqref{eq:model}, \(\phi_{A_{\Gamma_t}}=\Gamma_t(0)=\phi_t\)
and \(s_{\Gamma_t,P}\) is compatible with the trace.
By \cref{lem:horizontal,lem:blocks}, the columns
of \(h_{\Gamma_t}\) are horizontal for the Getzler--Gauss--Manin
connection. Since \(P\) is independent of \(t\), the same holds
for \(h_{\Gamma_t}P\). Thus
\[
 (h_{\Gamma_t}P)^{-1}\nabla^{\mathrm{GGM}}_{\partial_t}
 (h_{\Gamma_t}P)=\partial_t.
\]
In this frame the connection preserves \(V[[t]][u^{-1}]\), as required
by Shen and Tu, and the fixed insertions \(y_j\) have zero covariant
derivative. The additional insertion in the divisor equation is
\(\partial_t(u\phi_t)=u\dot\phi_t=-z\dot\phi_t\).\footnote{%
We correct a minor sign slip in the proof of \cite[Lemma~6.7, p.~45]{Shen-Tu_26}.
Since \(c(1_A,m_2(x,y))=c(x,y)\), the last calculation gives
\(-\tau_A\circ b\{\dot m\}=-\zeta\), where \(\zeta\) is defined in (6.14).
We use \(-\zeta\) on the left of (6.17) and at the distinguished output
\(Q\) in (6.15) throughout the homotopy. By flatness of \(K\), this
functional is \(E(u\dot\phi_t,-)\) in our horizontal frame, in agreement
with (6.13).}
\end{proof}

To return to the reference splitting, we need to know what happens
to the last insertion in~\eqref{eq:compatible} under the \(R\)-matrix action.

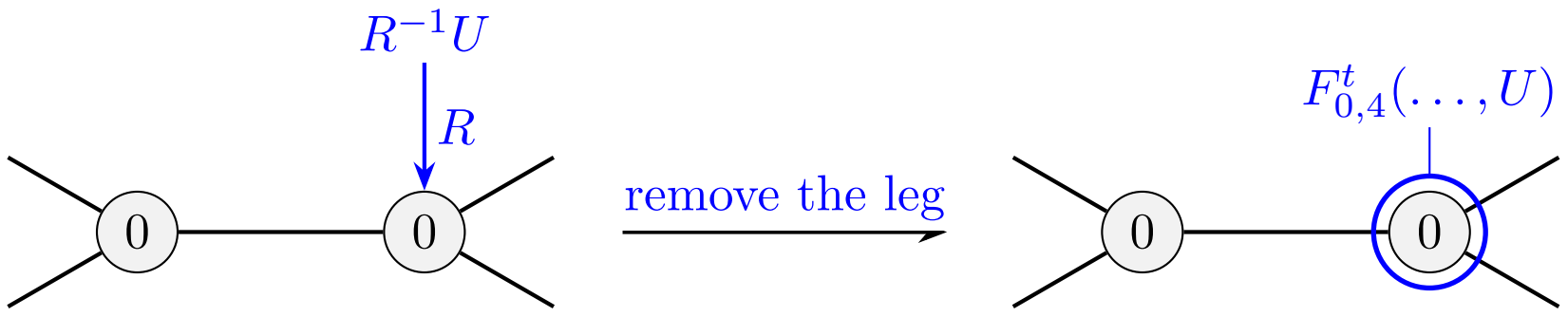
\begin{figure}[htbp]
\centering
\begin{tikzpicture}[font=\small]
 \foreach \shift in {0,7}{
   \begin{scope}[xshift=\shift cm]
    \node[genus] (l\shift) at (0,0) {\(0\)};
    \node[genus] (r\shift) at (2,0) {\(0\)};
    \draw[curve] (-.9,.52)--(l\shift)--(-.9,-.52)
                 (l\shift)--(r\shift)
                 (2.9,.52)--(r\shift)--(2.9,-.52);
   \end{scope}
 }
 \draw[arrow,draw=accent] (2,1.18) node[above,tag]{\(R^{-1}U\)}
       --node[right,tag]{\(R\)} (r0);
 \draw[arrow] (3.38,0)--node[above,tag]{remove the leg}(5.64,0);
 \draw[draw=accent,line width=1pt] (r7) circle (.39);
 \node[tag] at (9,.96) {\(F^t_{0,4}(\ldots,U)\)};
 \draw[draw=accent,thin] (9,.73)--(9,.4);
\end{tikzpicture}
\caption{The leg labeled by \(R^{-1}U\) gives the insertion
\(R(R^{-1}U)=U\) at the indicated vertex.}
\label{fig:leg}
\end{figure}

\begin{lemma}\label[lemma]{lem:extra}
Let \(F^t\) be a family of tame forms. Suppose that for some
\(U\in zV[[z,t]]\) we have
\[
 \frac{\partial}{\partial t}F^t_{g,n}(\mathbf y)
 =F^t_{g,n+1}(\mathbf y,U)
\]
for all stable \((g,n)\) with \(n\ge1\) and all \(\mathbf y\).
Then for any \(R\)-matrix independent of \(t\),
\begin{equation}\label{eq:extra}
 \frac{\partial}{\partial t}(\G_R F^t)_{g,n}(\mathbf y)
 =(\G_R F^t)_{g,n+1}(\mathbf y,R^{-1}U).
\end{equation}
\end{lemma}
\begin{proof}
Since \(R\) is independent of \(t\), the leg and edge contributions
in \eqref{eq:G} are fixed. Thus differentiating the contribution of
a graph \(G\) amounts to inserting \(U\) at one vertex \(v\) and
summing over all vertices. By \cref{def:action}, a new
leg labeled by \(R^{-1}U\) gives precisely this insertion at
\(v\), as in \cref{fig:leg}.

Adding the new labeled leg at vertices in the same \(\Aut G\)-orbit
gives isomorphic graphs. Restriction to \(G\) identifies the
automorphism group of the new graph with the stabilizer
\(\Aut(G,v)\) of \(v\) in \(\Aut G\). The orbit thus contributes
the weight \(1/|\Aut(G,v)|\).

It remains to consider graphs on the right-hand side for which
removing the new leg makes \(v\) unstable. If \(v\) is trivalent
of genus zero, its contribution vanishes by tameness since \(U\)
is divisible by \(z\). The only other possibility is an isolated
genus-one vertex with just the new leg, which is excluded by
\(n\ge1\).
\end{proof}

For the family \(\Gamma_t=P\phi_t\) of \cref{cor:compatible},
put \(R(z)=P(-z)\).
Since \(s_{\Gamma_t,P}P^{-1}=s_{\Gamma_t,I}\), applying
\cref{prop:wick} with \(P^{-1}\) gives
\[
 F_{\Gamma_t,I}=\G_{R^{-1}}F_{\Gamma_t,P}.
\]
Applying \cref{lem:extra} with \(R^{-1}\) in place of \(R\)
changes the additional insertion to
\(-zR(z)\dot\phi_t=-z\dot\Gamma_t(-z)\). Hence
\begin{equation}\label{eq:pass}
 \frac{\partial}{\partial t}(F_{\Gamma_t,I})_{g,n}(\mathbf y)
 =(F_{\Gamma_t,I})_{g,n+1}\bigl(\mathbf y,-z\dot\Gamma_t(-z)\bigr).
\end{equation}

\subsection{Variation of the Calabi--Yau class in rank one}

By \cref{lem:factor-cei}, we can compute \(F_{\Gamma,I}\)
one factor at a time. In the notation of \cref{sec:rank-one-class},
fix the weight \(\lambda\in\CC^\times\) and vary the higher
multiplications by \eqref{eq:inverse} so that
\[
 \gamma_t(u)=\lambda+th(u),\qquad h(u)\in u\CC[[u]].
\]
Unless \(h=0\), this family cannot be written as \(P(u)\phi_t\)
with \(P\) independent of \(t\), as required in \eqref{eq:pass}.
Indeed, \(\phi_t=\gamma_t(0)=\lambda\). The idea is to add two
auxiliary factors and realize \(\gamma_t\) as the first component
of a rank-three family \(P_*(u)\phi_t\).

\begin{proposition}\label[proposition]{prop:single}
Let \(F^t=F_{\gamma_t,I}\) denote the CEI of this rank-one
family at the reference splitting. For \(n\ge1\) and \(2g-2+n>0\),
\begin{equation}\label{eq:single}
 \frac{\partial}{\partial t}F^t_{g,n}(\mathbf y)
 =F^t_{g,n+1}\bigl(\mathbf y,-zh(-z)\bigr).
\end{equation}
\end{proposition}

\begin{proof}
It suffices to construct a family as in \cref{cor:compatible}
whose first factor has weight \(\lambda\) and which satisfies
\begin{equation}\label{eq:three}
 \Gamma_t(u)=P_*(u)\phi_t
 =\begin{pmatrix}\lambda+th(u)\\ \ast\\ \ast\end{pmatrix}.
\end{equation}
To see why the last two components do not matter, take all \(n\)
insertions in the first factor in~\eqref{eq:pass}. At the reference
splitting, \cref{lem:factor-cei} identifies the left-hand side
with the derivative of the rank-one CEI. Since \(n\ge1\), the same
lemma shows that only the first component of \(-z\dot\Gamma_t(-z)\)
contributes on the right-hand side. By \eqref{eq:three} this is
\(-zh(-z)\), as illustrated in \cref{fig:triple}.

How do we choose the first row of \(P_*(u)\)? With one extra
factor we could try
\[
 \begin{pmatrix}1&h(u)\end{pmatrix}
 \begin{pmatrix}\lambda\\t\end{pmatrix}=\lambda+th(u).
\]
This choice fails for two reasons. The second coordinate \(t\)
is not a unit in \(\CC[[t]]\), and the pairing of the proposed row
with its value at \(-u\) is \(1+h(u)h(-u)\), whereas symplecticity
requires \(1\).

With two extra factors we can write \(t\) as the difference of
the two units \(1+t/2\) and \(1-t/2\). We fix the weights of the
two extra factors at \(1\) and \(\ii\), respectively, and take
\begin{equation}\label{eq:plane}
 \begin{pmatrix}1&h(u)&\ii h(u)\end{pmatrix}
 \underbrace{\begin{pmatrix}\lambda\\1+t/2\\\ii(1-t/2)\end{pmatrix}}_{\phi_t}
 =\lambda+h(u)(1+t/2)-h(u)(1-t/2)=\lambda+th(u).
\end{equation}
Since \(\ii^2=-1\), the two auxiliary terms enter the matrix
product with opposite signs. The same identity makes their
contributions cancel when we pair the row at \(u\) with the row
at \(-u\) using the standard symmetric bilinear form on \(\CC^3\),
\[
 1+h(u)h(-u)+\ii^2 h(u)h(-u)=1.
\]

To complete this row to a symplectic matrix, put
\begin{equation}\label{eq:aux}
 M(u)=\begin{pmatrix}
  0&h(u)&\ii h(u)\\
  -h(-u)&0&0\\
  -\ii h(-u)&0&0
 \end{pmatrix},\qquad
 P_*(u)=\exp M(u).
\end{equation}
Since \(M(-u)^{\mathsf T}=-M(u)\) and \(M(0)=0\), \(P_*\) is
symplectic and \(P_*(0)=I\). By the same cancellation, the first
row of \(M^2\) vanishes. Hence the first row of \(\exp M\) is
\((1,h(u),\ii h(u))\), which proves \eqref{eq:three}.
\end{proof}

\begin{figure}[htbp]
\centering
\begin{tikzpicture}[font=\small]
 \node (p) at (0,0) {\(-z\dot\phi_t=
   -z\begin{pmatrix}{\color{accent}0}\\1/2\\-\ii/2\end{pmatrix}\)};
 \node (g) at (6,0) {\(-z\dot\Gamma_t(-z)=
   \begin{pmatrix}{\color{accent}-zh(-z)}\\ \ast\\ \ast\end{pmatrix}\)};
 \node (s) at (11.6,0) {\(\color{accent}-zh(-z)\)};
 \draw[arrow] (p)--node[tag,above]{\(P_*(-z)\)}(g);
 \draw[arrow] (g)--node[tag,above]{first component}(s);
\end{tikzpicture}
\caption{The additional insertion at the reference splitting
and its projection onto the first factor.}
\label{fig:triple}
\end{figure}

In \cref{ex:M04}, take
\(\lambda=1\) and \(h(u)=R(-u)-1=au+O(u^2)\).
By \eqref{eq:inverse}, \(m_4(\eps^{\otimes4})=-\tfrac{ta}{3}1\).
The additional insertion in \eqref{eq:single} is \(az^2+O(z^3)\).
By tameness and \cref{prop:point},
\[
 \left.\frac{\partial}{\partial t}F^t_{0,4}(1,1,1,1)\right|_{t=0}
 =a F^0_{0,5}(1,1,1,1,z^2)
 =a\int_{\M_{0,5}}\psi_5^2=a.
\]
Two such insertions have total descendant degree at least four,
exceeding \(\dim_\CC\M_{0,6}=3\). The second derivative therefore
vanishes by tameness. Thus \(F^t_{0,4}(1,1,1,1)=ta\).

To recover the missing \(a\) in \cref{ex:M04}, we need to set \(t=1\).
The following lemma justifies this step for our formal family.

\begin{lemma}\label[lemma]{lem:specialization}
Let \(F^t=F_{\gamma_t,I}\) be as in \cref{prop:single}. For fixed
insertions \(\mathbf y\in\CC[[z]]^n\), \(F^t_{g,n}(\mathbf y)\)
is a polynomial in \(t\) and
\[
 \left.F^t_{g,n}(\mathbf y)\right|_{t=t_0}
 =(F_{\gamma_{t_0},I})_{g,n}(\mathbf y)
 \qquad(t_0\in\CC).
\]
\end{lemma}
\begin{proof}
By tameness we may take \(y_j\in\CC[z]\). We construct \(S\) and
\(\delta\) in \eqref{eq:cei} over \(\CC[t]\).

By~\eqref{eq:inverse}, \(f_t'(0)=1\) and
\(f_t,f_t^{-1},W_t\in\CC[t][[x]]\). Since \(W_t'(x)=x+O(x^3)\),
\(bX_j\) has leading term \(Y_{j-1}\) by~\eqref{eq:words}. Thus
\[
 (L,b)=\CC[t]X_0\oplus\bigoplus_{j\ge1}
 \bigl(\CC[t]X_j\xrightarrow{\,b\,}\CC[t]\,bX_j\bigr).
\]
By~\eqref{eq:column} we can take
\[
 S X_0=h_{f_t},\qquad S X_j=X_j,\qquad S(bX_j)=DX_j\quad(j\ge1).
\]
Then \(DS=Sb\) and \(S=I\bmod u\), so \(S^{-1}\) is also defined
over \(\CC[t]\).

Conjugating the contraction \(bX_j\mapsto X_j\) and the projection
onto \(\CC[t]X_0\) by the map induced by \(S\) on \(L_-\) gives
\(k\) and \(\pi\) with
\[
 Dk+kD=I-\pi,\qquad
 [D,k\otimes I+\pi\otimes k]=I-\pi\otimes\pi.
\]
By~\cite[Lemma~7.7]{Caldararu-Tu_24}, \(H_S-H_S^{\rm sym}\) is closed
and vanishes on pairs of cycles at every \(t_0\in\CC\), hence over
\(\CC[t]\). Since \(\pi\) takes values in cycles, we can take
\(\delta\) to be the graded skew-symmetric part of
\((H_S-H_S^{\rm sym})\circ(k\otimes I+\pi\otimes k)\).

Only finitely many powers of \(u\) occur at each vertex and there are
no directed cycles, so each graph contributes a polynomial in \(t\).
At \(t=t_0\), these choices of \(S\) and \(\delta\) give the graph
formula for \((A_{W_{t_0}},s_{f_{t_0}})\).
\end{proof}

\subsection{Proof of Theorem~\ref{thm:main}}

The following theorem shows that we can realize the translation and
the \(R\)-matrix action independently by varying the higher
multiplications and the splitting, respectively. \cref{thm:main}
will follow from Givental--Teleman reconstruction.

\begin{theorem}\label{thm:master}
Let \(\Omega\) be a semisimple CohFT with flat unit \(\one\)
and topological part \(\omega\). For
\(\Gamma(u)\in V[[u]]\) with \(\Gamma(0)=\one\) and any symplectic
\(P(u)=I+O(u)\), the CEI of \((A_\Gamma,s_{\Gamma,P})\) satisfy
\begin{equation}\label{eq:master}
 F_{\Gamma,P}
   =\G_{P(-z)}\T_{\,z(\one-\Gamma(-z))} F^\omega
 \qquad (2g-2+n>0,\ n\ge1).
\end{equation}
\end{theorem}
\begin{proof}
On the \(i\)-th factor put
\[
 \gamma_t(u)=\ell_i+t\bigl(\Gamma_i(u)-\ell_i\bigr),\qquad
 T_i(z)=z\bigl(\ell_i-\Gamma_i(-z)\bigr),\qquad F^t=F_{\gamma_t,I}.
\]
Since \(\Gamma_i(0)=\ell_i\), we can apply \cref{prop:single}.
Each \(t\)-derivative inserts a copy of \(T_i\), which is independent
of \(t\). Taylor's formula at \(t=0\) gives
\begin{equation}\label{eq:integrate}
 F^t_{g,n}(\mathbf y)
 =\sum_{m=0}^{3g-3+n}\frac{t^m}{m!}
   F^0_{g,n+m}(\mathbf y,\underbrace{T_i,\ldots,T_i}_{m})
 =(\T_{tT_i}F^0)_{g,n}(\mathbf y).
\end{equation}
Indeed, \(T_i\in z^2\CC[[z]]\), so tameness requires
\(2m\le 3g-3+n+m\) for a nonzero term.

By \cref{lem:specialization}, we may set \(t=1\) in \eqref{eq:integrate}
to obtain
\[
 F_{\Gamma_i,I}=\T_{T_i}F_{\ell_i,I}.
\]
Since \(\sum_i T_i(z)e_i=z(\one-\Gamma(-z))\), we can now combine
the factors by \cref{lem:factor-cei}. Using \eqref{eq:base-change}
and \cref{prop:point}, we obtain
\[
 F_{\Gamma,P}=\G_{P(-z)}F_{\Gamma,I}
 =\G_{P(-z)}\T_{\,z(\one-\Gamma(-z))}F_{\one,I}
 =\G_{P(-z)}\T_{\,z(\one-\Gamma(-z))}F^\omega.
 \qedhere
\]
\end{proof}

We now return to \cref{thm:main}. Recall that our goal is to realize
the descendants of a given semisimple CohFT \(\Omega\) with flat unit
as categorical enumerative invariants. By \cref{thm:master}, it remains
to choose \(\Gamma\) and \(P\) such that
\[
 F_{\Gamma,P}=F^\Omega.
\]

\begin{proof}[Proof of \cref{thm:main}]
Let \(R\) be as in \cref{thm:teleman}. Comparing
\eqref{eq:master} with \eqref{eq:reconstruct}, we take
\[
 P(u)=R(-u),\qquad \Gamma(u)=P(u)\one=R(-u)\one.
\]
By~\eqref{eq:algebra}--\eqref{eq:model},
\(s_{\Gamma,P}(\iota_\Gamma(\one))=\Xi_{A_\Gamma}\).
Since \(z(\one-\Gamma(-z))=T_R(z)\), we obtain
\begin{equation}\label{eq:end}
 F_{\Gamma,P}=\G_R\T_{T_R}F^\omega=F^\Omega .
\end{equation}
Thus \((A,s,\iota)=(A_\Gamma,s_{\Gamma,P},\iota_\Gamma)\)
satisfies \eqref{eq:main}. The last assertion follows from
\cref{lem:change}.
\end{proof}

\appendix
\section{The Hodge bundle example}\label[appendix]{sec:hodge}

Amorim and Tu \cite[Remark~6.10]{Amorim-Tu_22} suggested that a
suitable splitting for \(\Cl\) might recover the linear Hodge
integrals. In our construction we retain the binary multiplication
on \(\Cl\) and vary both the higher multiplications and the splitting.
The resulting algebra is \(A_\infty\)-isomorphic to \(\Cl\), although
the isomorphism need not be cyclic.

\begin{definition}
The \emph{Hodge bundle} \(\mathbb E\) on \(\M_{g,n}\) has rank \(g\) and fiber
\(H^0(C,\omega_C)\) over \((C,p_1,\ldots,p_n)\), where \(\omega_C\)
is the dualizing sheaf. Write \(\lambda_r=c_r(\mathbb E)\).
The total Chern class defines a CohFT on \(\CC\) with unit \(1\),
\(\eta(1,1)=1\) and
\[
 \Omega_{g,n}(1,\ldots,1)=c(\mathbb E)=1+\lambda_1+\cdots+\lambda_g.
\]
\end{definition}

The topological part is the theory of a point. Pandharipande
\cite[Section~1.3]{Pandharipande_18} gives the \(R\)-matrix
\begin{equation}\label{eq:hodge-R}
 R(z)=\exp\!\left(-\sum_{m\ge1}
 \frac{B_{2m}}{2m(2m-1)}z^{2m-1}\right)=1-\frac{z}{12}+O(z^2),
\end{equation}
where \(B_{2m}\) are the Bernoulli numbers. Taking \(\ell_1=1\)
in \eqref{eq:metric}, we have \(e_1=1\), so \eqref{eq:choice} gives
\(P(u)=\Gamma(u)=R(-u)\). \cref{prop:inverse} with
\(\lambda=1\) determines \(W\) by
\[
 W(f(y))=\frac{y^2}{2},\qquad
 f(y)=\sum_{j\ge0}\frac{[u^j]P(u)}{(2j+1)!!}\,y^{2j+1}.
\]

\begin{proposition}\label[proposition]{prop:hodge-W}
The potential \(W\) is given by
\[
 W(x)=x\coth x-1+\log\!\left(\frac{\sinh x}{x}\right)
     =\frac{x^2}{2}-\frac{x^4}{36}+\frac{x^6}{405}+O(x^8).
\]
\end{proposition}

For \(A=A_W\), the first two nonzero products on \(\eps\) are
\(m_2(\eps,\eps)=\tfrac12 1_A\) and \(m_4(\eps^{\otimes4})=-\tfrac1{36}1_A\).
By \eqref{eq:column} and \eqref{eq:model}, the splitting
\(s=s_{\Gamma,P}\) sends \(v=[\eps]\) to \(P(u)[h_f]=\Xi_A\).
Thus \((A,s)\) is the pair constructed in the proof of
\cref{thm:main} for \(c(\mathbb E)\).

We illustrate \cref{thm:master} for
\((g,n)=(0,3),(0,4)\), and \((1,1)\).
On \(\M_{0,3}\) only the constant term of \(R\) contributes, so
\(F^{A,s}_{0,3}(v,v,v)=1\). For the Hodge theory, the four-point
example of \cref{sec:intro} specializes to \(a=1/12\).
By \eqref{eq:edge} and \eqref{eq:hodge-R}, we have
\(E_R(0,0)=1/12\) and \(T_R(z)=z^2/12+O(z^3)\).
The four legs, the three boundary points and the additional marking give, respectively,
\[
 F^{A,s}_{0,4}(v,v,v,v)=-\frac4{12}+\frac3{12}+\frac1{12}=0.
\]

Since \(\dim_\CC\M_{1,1}=1\), only \(\lambda_1\) contributes to
the integral of \(c(\mathbb E)=1+\lambda_1\). Thus
\(F^{A,s}_{1,1}(v)\) equals the integral of \(\lambda_1\).
The contributions of the leg and the extra marking cancel by
the string equation,
\[
 -\frac1{12}\int_{\M_{1,1}}\psi_1
 +\frac1{12}\int_{\M_{1,2}}\psi_2^2=0.
\]
The remaining graph has a single genus-zero vertex with a loop.
Interchanging the two half-edges of the loop gives the unique
nontrivial automorphism, hence the factor \(1/2\). Thus
\[
 \int_{\M_{1,1}}\lambda_1=F^{A,s}_{1,1}(v)
 =\frac12 E_R(0,0)=\frac1{24}.
\]

\begingroup
\setlength{\emergencystretch}{1em}
\printbibliography

@Misc{Amorim-Tu_22,
  author        = {Amorim, Lino and Tu, Junwu},
  title         = {On the {Morita} invariance of categorical enumerative invariants},
  year          = {2022},
  archiveprefix = {arXiv},
  eprint        = {2209.02744},
  primaryclass  = {math.AG},
  note          = {\href{https://arxiv.org/abs/2209.02744v2}{arXiv:2209.02744v2}},
}

@Misc{Caldararu-Costello-Tu_20,
  author        = {Andrei C\u{a}ld\u{a}raru and Kevin Costello and Junwu Tu},
  title         = {Categorical enumerative invariants, {I}: String vertices},
  year          = {2020},
  archiveprefix = {arXiv},
  eprint        = {2009.06673},
  note          = {\href{https://arxiv.org/abs/2009.06673v1}{arXiv:2009.06673v1}},
  primaryclass  = {math.AT},
}

@Misc{Limits26,
  author        = {Andrei C\u{a}ld\u{a}raru and Bohan Fang and Junwu Tu},
  title         = {On the limiting behavior of categorical enumerative invariants},
  year          = {2026},
  archiveprefix = {arXiv},
  eprint        = {2612.30323},
  primaryclass  = {math.AG},
  note          = {\href{https://arxiv.org/abs/2612.30323v1}{arXiv:2612.30323v1}},
}

@Article{Caldararu-Li-Tu_21,
  author  = {C\u{a}ld\u{a}raru, Andrei and Li, Si and Tu, Junwu},
  title   = {Categorical primitive forms and {Gromov--Witten}
             invariants of {$A_n$} singularities},
  journal = {Int. Math. Res. Not. IMRN},
  year    = {2021},
  number  = {24},
  pages   = {18489--18519},
  doi     = {10.1093/imrn/rnz315},
}

@Misc{Caldararu-Tu_24,
  author        = {Andrei C\u{a}ld\u{a}raru and Junwu Tu},
  title         = {Effective categorical enumerative invariants},
  year          = {2024},
  archiveprefix = {arXiv},
  eprint        = {2404.01499},
  note          = {\href{https://arxiv.org/abs/2404.01499v1}{arXiv:2404.01499v1}},
  primaryclass  = {math.AG},
}

@article {Costello_07,
    AUTHOR = {Costello, Kevin},
     TITLE = {Topological conformal field theories and {C}alabi-{Y}au
              categories},
   JOURNAL = {Adv. Math.},
    VOLUME = {210},
      YEAR = {2007},
    NUMBER = {1},
     PAGES = {165--214},
       DOI = {10.1016/j.aim.2006.06.004},
       URL = {https://doi.org/10.1016/j.aim.2006.06.004},
}

@incollection {Getzler_93,
    AUTHOR = {Getzler, Ezra},
     TITLE = {Cartan homotopy formulas and the {G}auss-{M}anin connection in
              cyclic homology},
 BOOKTITLE = {Quantum deformations of algebras and their representations
              ({R}amat-{G}an, 1991/1992; {R}ehovot, 1991/1992)},
    SERIES = {Israel Math. Conf. Proc.},
    VOLUME = {7},
     PAGES = {65--78},
 PUBLISHER = {Bar-Ilan Univ., Ramat Gan},
      YEAR = {1993},
}

@Article{Givental_01a,
  author     = {Givental, Alexander B.},
  title      = {Gromov-{W}itten invariants and quantization of quadratic {H}amiltonians},
  year       = {2001},
  number     = {4},
  pages      = {551--568},
  volume     = {1},
  doi        = {10.17323/1609-4514-2001-1-4-551-568},
  journal    = {Mosc. Math. J.},
  url        = {https://doi.org/10.17323/1609-4514-2001-1-4-551-568},
}

@article {Kontsevich-Manin_94,
    AUTHOR = {Kontsevich, M. and Manin, Yu.},
     TITLE = {Gromov-{W}itten classes, quantum cohomology, and enumerative
              geometry},
   JOURNAL = {Comm. Math. Phys.},
    VOLUME = {164},
      YEAR = {1994},
    NUMBER = {3},
     PAGES = {525--562},
       URL = {http://projecteuclid.org/euclid.cmp/1104270948},
}

@inproceedings {Pandharipande_18,
    AUTHOR = {Pandharipande, Rahul},
     TITLE = {Cohomological field theory calculations},
 BOOKTITLE = {Proceedings of the {I}nternational {C}ongress of
              {M}athematicians---{R}io de {J}aneiro 2018. {V}ol. {I}.
              {P}lenary lectures},
     PAGES = {869--898},
 PUBLISHER = {World Sci. Publ., Hackensack, NJ},
      YEAR = {2018},
}

@article {Pandharipande-Pixton-Zvonkine_15,
    AUTHOR = {Pandharipande, Rahul and Pixton, Aaron and Zvonkine, Dimitri},
     TITLE = {Relations on {$\overline{\mathscr{M}}_{g,n}$} via {$3$}-spin
              structures},
   JOURNAL = {J. Amer. Math. Soc.},
    VOLUME = {28},
      YEAR = {2015},
    NUMBER = {1},
     PAGES = {279--309},
       DOI = {10.1090/S0894-0347-2014-00808-0},
       URL = {https://doi.org/10.1090/S0894-0347-2014-00808-0},
}

@Misc{Shen-Tu_26,
  author        = {Shen, Yefeng and Tu, Junwu},
  title         = {{B}-model categorical enumerative invariants and holomorphic anomaly equations},
  year          = {2026},
  archiveprefix = {arXiv},
  eprint        = {2606.07960},
  primaryclass  = {math.AG},
  note          = {\href{https://arxiv.org/abs/2606.07960v2}{arXiv:2606.07960v2}},
}

@article {Sheridan_19,
    AUTHOR = {Sheridan, Nick},
     TITLE = {Formulae in noncommutative {H}odge theory},
   JOURNAL = {J. Homotopy Relat. Struct.},
    VOLUME = {15},
      YEAR = {2020},
    NUMBER = {1},
     PAGES = {249--299},
       DOI = {10.1007/s40062-019-00251-2},
       URL = {https://doi.org/10.1007/s40062-019-00251-2},
}

@article {Teleman_12,
    AUTHOR = {Teleman, Constantin},
     TITLE = {The structure of 2{D} semi-simple field theories},
   JOURNAL = {Invent. Math.},
    VOLUME = {188},
      YEAR = {2012},
    NUMBER = {3},
     PAGES = {525--588},
       DOI = {10.1007/s00222-011-0352-5},
       URL = {https://doi.org/10.1007/s00222-011-0352-5},
}

@article {Tu_21,
    AUTHOR = {Tu, Junwu},
     TITLE = {Categorical enumerative invariants of the ground field},
   JOURNAL = {Selecta Math. (N.S.)},
    VOLUME = {32},
      YEAR = {2026},
    NUMBER = {4},
     PAGES = {Paper No. 73},
       DOI = {10.1007/s00029-026-01174-6},
       URL = {https://doi.org/10.1007/s00029-026-01174-6},
}

@Misc{TuTranslation,
  author        = {Tu, Junwu},
  howpublished  = {Unpublished notes on the translation formula for categorical enumerative invariants},
  note          = {mentioned in a personal communication to Yunfan He in December 2026},
}
\endgroup
\end{document}